\documentclass[11pt,a4paper]{article}
\usepackage[T1]{fontenc}
\usepackage{lmodern,amsmath,amsthm,amssymb}
\usepackage[margin=27mm,top=25mm,bottom=26mm,headheight=15pt]{geometry}
\usepackage{xcolor,microtype,fancyhdr,titlesec}
\definecolor{ink}{HTML}{164875}
\usepackage[colorlinks=true,linkcolor=ink,citecolor=ink,urlcolor=ink,
 pdftitle={The upper tail of maximal character sums of fixed odd order},
 pdfauthor={Zikang Dong and Ruihua Wang}]{hyperref}
\titleformat{\section}{\large\bfseries\color{ink}}{\thesection.}{.55em}{}
\titleformat{name=\section,numberless}{\large\bfseries\color{ink}}{}{0pt}{}
\newtheorem{theorem}{Theorem}
\newtheorem{lemma}[theorem]{Lemma}
\newtheorem{proposition}[theorem]{Proposition}
\newtheorem{conjecture}{Conjecture}
\newtheorem{corollary}{Corollary}
\renewcommand{\Re}{\operatorname{Re}}
\newcommand{\ord}{\operatorname{ord}}
\newcommand{\E}{\mathbb E}
\newcommand{\Z}{\mathbb Z}
\newcommand{\e}{\mathrm e}
\newcommand{\om}{\mathcal O}
\allowdisplaybreaks[1]
\titleformat{\subsection}{\normalsize\bfseries\color{ink}}{}{0pt}{}
\titlespacing*{\subsection}{0pt}{9pt plus 2pt minus 2pt}{4pt}
\hypersetup{bookmarksnumbered=true,bookmarksdepth=2,linktoc=all}
\makeatletter
\renewcommand*\l@section{\@dottedtocline{1}{0pt}{1.8em}}
\renewcommand*\l@subsection{\@dottedtocline{2}{3.05em}{0pt}}
\makeatother
\newcommand{\introheading}[2]{\phantomsection\addcontentsline{toc}{subsection}{#2}\subsection*{#1}}
\newcounter{paperauthor}
\newcounter{paperemail}
\renewcommand{\author}[1]{%
  \stepcounter{paperauthor}%
  \expandafter\def\csname papername\arabic{paperauthor}\endcsname{#1}}
\newcommand{\address}[2][]{\expandafter\def\csname paperaffil#1\endcsname{#2}}
\newcommand{\email}[1]{%
  \stepcounter{paperemail}%
  \expandafter\def\csname papermail\arabic{paperemail}\endcsname{#1}}
\newcommand{\authorname}[1]{\csname papername#1\endcsname}
\newcommand{\authoraddress}[1]{\csname paperaffil\authorname{#1}\endcsname}
\newcommand{\authoremail}[1]{%
  \href{mailto:\csname papermail#1\endcsname}{\texttt{\csname papermail#1\endcsname}}}

\author{Zikang Dong}
\author{Ruihua Wang}

\address[Zikang Dong]{School of Mathematical Sciences, Soochow University, Suzhou 215006, P. R. China}
\address[Ruihua Wang]{School of Fundamental Sciences, Hainan Bielefeld University of Applied Sciences, Danzhou 578101, P. R. China}

\email{zikangdong@gmail.com}
\email{ruih.wan9@gmail.com}

\begin{document}
\thispagestyle{plain}
\begingroup
\centering
\setlength{\parskip}{0pt}
{\LARGE\bfseries Explicit bounds for  odd order character sums \par}
\vspace{9pt}
{\large \authorname{1}\textsuperscript{1}\enspace and\enspace
 \authorname{2}\textsuperscript{2}\par}
\vspace{5pt}
{\footnotesize
 \textsuperscript{1}\authoraddress{1}\par
 \textsuperscript{2}\authoraddress{2}\par
 \vspace{3pt}
 \textsuperscript{1}\authoremail{1}\qquad\textsuperscript{2}\authoremail{2}\par}
\endgroup
\begin{abstract}
\setlength{\abovedisplayskip}{5pt}
\setlength{\belowdisplayskip}{5pt}
\setlength{\abovedisplayshortskip}{3pt}
\setlength{\belowdisplayshortskip}{4pt}
For a fixed odd integer $g\ge3$, let $V_j(Q)$ be the $j$th largest normalized
maximal character sum $q^{-1/2}\max_{u\le q}|\sum_{n\le u}\chi(n)|$
among the $N_g(Q)$ primitive characters of order $g$ and conductor
$Q<q\le2Q$. Write $\log_k$ for the $k$th iterated logarithm and set
\[
 \delta_g=1-\frac{g}{\pi}\sin\frac{\pi}{g},\qquad
 J=\left\lfloor Q^{1-1/\log_2 Q}\right\rfloor .
\]
For each fixed $0<s<1$ we prove unconditionally
\[
 \frac{V_{\lfloor Q\exp(-(\log Q)^s)\rfloor}(Q)}{V_J(Q)}
     =s^{1-\delta_g}+o(1).
\]
More generally, we determine $V_j(Q)$ up to relative error $o(1)$
by a finite maximum of Euler products over primes up to
$\log(N_g(Q)/j)$, uniformly for $J\le j=o(N_g(Q))$.
These results hold also for squarefree conductors. We give explicit
lower bounds for $V_J(Q)$ in every sufficiently large dyadic interval
and determine the upper tail at growing absolute thresholds.
Under the generalized Riemann hypothesis the upper and lower
bounds for $V_J(Q)$ differ by a factor of $2^{\delta_g}+o(1)$, and
$V_1(Q)/V_J(Q)\le 2^{1-\delta_g}+o(1)$.
We also prove, unconditionally, that every primitive character of
order $g$ satisfies
\[
 \max_{u\le q}\left|\sum_{n\le u}\chi(n)\right|
 \ll_g \sqrt q\,\frac{(\log q)^{1-\delta_g}(\log_3 q)^{\delta_g}}
                        {(\log_2 q)^{1/4}} .
\]
\end{abstract}

\begingroup
\small
\setlength{\parskip}{1pt}
\setlength{\parindent}{0pt}
\pdfbookmark[1]{Contents}{fronttoc}
\tableofcontents
\endgroup
\clearpage
\begingroup
\setlength{\abovedisplayskip}{6pt}
\setlength{\belowdisplayskip}{6pt}
\setlength{\abovedisplayshortskip}{3pt}
\setlength{\belowdisplayshortskip}{4pt}
\section{Introduction}\label{sec:intro}
Fix an odd integer $g\ge3$. We count each primitive Dirichlet
character of exact order $g$ and conductor $Q<q\le2Q$ once,
including ties. Thus $V_1(Q)\ge V_2(Q)\ge\cdots$ are the values of
$M(\chi)/\sqrt q$ in decreasing order, where
\[
 M(\chi)=\max_{1\le t\le q}\left|\sum_{n\le t}\chi(n)\right|.
\]
We write $\mathcal F_g(Q)$ for this family and
$N_g(Q)=\#\mathcal F_g(Q)$ for its size. A superscript $\mathrm{sf}$
on $\mathcal F_g$, $N_g$ or $V_j$ denotes restriction to squarefree conductors.
Throughout, $\log_j$ is the $j$th iterated natural logarithm and
$\gamma$ is Euler's constant. We use the notation
\[
 \delta_g=1-\frac{g}{\pi}\sin\frac{\pi}{g},\qquad
 J=\left\lfloor Q^{1-1/\log_2 Q}\right\rfloor .
\]

\subsection*{The breakthrough of Granville and Soundararajan}
The P\'olya--Vinogradov inequality gives $M(\chi)\ll\sqrt q\log q$
for every nonprincipal character modulo $q$. Under the generalized
Riemann hypothesis for Dirichlet $L$-functions (GRH), Montgomery and
Vaughan \cite{MV} replaced $\log q$ by $\log_2 q$. Paley's quadratic
examples \cite{Paley} show that this latter order of magnitude is
attained for infinitely many conductors.

In their pioneering work on large character sums, Granville and
Soundararajan \cite[Theorems~1 and~4]{GS} proved that for every
fixed odd $g\ge3$ and every primitive character of order $g$,
\[
 \frac{M(\chi)}{\sqrt q}\ll_g
 \begin{cases}
  (\log q)^{1-\delta_g/2+o(1)} & \text{unconditionally},\\[3pt]
  (\log_2 q)^{1-\delta_g/2+o(1)} & \text{under GRH}.
 \end{cases}
\]
This was the first unconditional saving of a positive power of
$\log q$ in the P\'olya--Vinogradov inequality throughout each
fixed odd-order family. It also showed that the order of a character
can force cancellation even on the smaller scale of the
Montgomery--Vaughan bound.

\subsection*{Opposite parity and the exponent of the logarithm}
The central idea of Granville and Soundararajan was to identify
which characters could give a large Fourier contribution. Building
on an observation of Hildebrand \cite{Hil}, they measured how
closely $\chi$ imitates a character $\xi$ on the primes by
\[
 \mathbb D(\chi,\xi;y)^2
   =\sum_{p\le y}\frac{1-\Re(\chi(p)\overline{\xi(p)})}{p}.
\]
Take $y=q$ unconditionally and $y=\log q$ under GRH. Among primitive
characters of conductor less than $(\log y)^{1/3}$, choose $\xi$
of conductor $m$ minimizing this distance. Their structural estimates
\cite[Theorems~2.1 and~2.4]{GS} give
\[
 \frac{M(\chi)}{\sqrt q}
 \ll (1-\chi(-1)\xi(-1))\frac{\sqrt m}{\varphi(m)}
       \log y\,\exp\!\left(-\frac12\mathbb D(\chi,\xi;y)^2\right)
       +(\log y)^{6/7}.
\]
For a given twist, the positive and negative frequencies cancel
when $\chi$ and $\xi$ have the same parity. Since $\chi$ has odd order,
$\chi(-1)=1$, so only an odd $\xi$ can contribute to the first term.
For precisely these $\xi$, Granville and Soundararajan
\cite[Lemma~3.2]{GS} proved
\[
 \mathbb D(\chi,\xi;y)^2\ge(\delta_g+o(1))\log_2 y .
\]
The factor $1/2$ in the exponential thus gives the saving $\delta_g/2$.
We shall retain the dependence of this distance bound on the order
of $\xi^g$ when optimizing the leading constant.

\par\endgroup
\clearpage
\subsection*{Why the order matters}
The hypotheses that $g$ is fixed and odd are both essential. Under GRH, Granville
and Soundararajan \cite[(1.5)]{GS} showed that every fixed even order
admits a sequence with $M(\chi)\gg_g\sqrt q\log_2 q$. Even among
characters of odd order, the same scale occurs if the order is allowed
to vary. Indeed, for primes $q\equiv3\pmod4$ every even character has
odd order, and the large sums on $[q/3,2q/3]$ in \cite[(1.8)]{GS}
give $M(\chi)\gg\sqrt q\log_2 q$ for some such characters.

\subsection*{From the exponent to the leading constant}
For fixed odd $g$, Granville and Soundararajan \cite[(1.4)]{GS}
also stated that under GRH there are arbitrarily large conductors
$q$ and primitive characters of order $g$ for which
\[
 \frac{M(\chi)}{\sqrt q}\gg_g (\log_2 q)^{1-\delta_g-o(1)}.
\]
They predicted that $1-\delta_g$ is the optimal exponent.
Goldmakher \cite[Theorems~2 and~3]{Gold} obtained this exponent,
up to $o(1)$, in both upper bounds and supplied a proof of the
lower bound under GRH. Goldmakher and
Lamzouri \cite{GoldLam} established the corresponding lower bound
unconditionally. Under GRH, Lamzouri and Mangerel
\cite[Theorem~1.2]{LM} and then Mangerel
\cite[Theorems~1.1 and~1.2]{Man} obtained, respectively,
\[
 \frac{M(\chi)}{\sqrt q}\ll_g
 \frac{(\log_2 q)^{1-\delta_g}}{(\log_3 q)^{1/4}}(\log_4 q)^{O_g(1)}
 \quad\text{and}\quad
 \frac{M(\chi)}{\sqrt q}\ll_g
 \frac{(\log_2 q)^{1-\delta_g}(\log_5 q)^{\delta_g}}{(\log_3 q)^{1/4}} .
\]
Mangerel also proved an unconditional lower bound of the latter
order along an infinite sequence. We give explicit constants and
bound the number of characters on either side of two asymptotically
equal thresholds in every sufficiently large dyadic interval.

\subsection*{How the two optimizations enter}
For a large sum we first identify an odd primitive character $\xi$
of small conductor $m$. At a prime $p\nmid m$, a character of order
$g$ can imitate $\xi(p)$ by choosing a $g$th root of unity.
The best local choice gives an Euler factor. The product of these
factors still depends on $\xi$, so we then maximize over $m$ and
$\xi$. To retain the leading constant, the upper bound must hold
with the same factor as the lower bound even when the Fourier sum
is cut off at an arbitrary point. Proposition~\ref{prop:cut} gives
this uniform estimate.

Averaging over the circle, the mean loss in projecting onto the
nearest $g$th root of unity is
\[
 \frac{g}{2\pi}\int_{-\pi/g}^{\pi/g}(1-\cos\theta)\,d\theta=\delta_g .
\]
For a character $\xi$ with $h=\ord(\xi^g)$, the mean projection
over the reduced residue classes modulo $m$ is instead
\[
 \frac{\sin(\pi/g)}{h}\cot\frac{\pi}{gh}
 =1-\delta_g-\frac{\pi\sin(\pi/g)}{3gh^2}+O_g(h^{-4}).
\]
The loss of order $h^{-2}$ accumulates over primes. At the scale
of $V_J(Q)$ it competes with the factor $m^{-1/2}$ from the
Fourier expansion and the missing Euler factors. The balance occurs
when $h$ and $m$ are both of order $\sqrt{\log_3 Q}$.

For a pointwise bound without GRH a different use of the same loss
is decisive. The real nonprincipal powers of $\xi^g$ contribute
only $O_g(h^{-2})$ in total Fourier weight. This lets us absorb
their contribution even in the presence of a possible exceptional
zero. The resulting bound is Theorem~\ref{thm:uncond} below.

\clearpage
\introheading{A finite maximum of Euler products}{Theorem 1. A finite maximum of Euler products}
For a prime $p$ and $|v|=1$ let
\[
 U_p(v)=
 \begin{cases}
 \displaystyle\max_{\zeta^g=1}\frac{1}{|1-\zeta\bar v/p|},
       &p>2,\\[6pt]
 \displaystyle\max_{\zeta^g=1}
    \frac{\max\{1,|1-\zeta\bar v|\}}{|1-\zeta\bar v/2|},&p=2 .
 \end{cases}
\]
The extra choice at two comes from translating the endpoint by half
a period. The factor $\max\{1,|1-\chi(2)\overline{\xi(2)}|\}$
appears in Granville and Mangerel \cite[Proposition~2.1, (2.5)]{GM}
in a different range of large values.

\begin{theorem}\label{thm:finite}
Unconditionally, as $Q\to\infty$,
\begin{equation}\label{eq:finite}
 V_J(Q)=(1+o(1))
 \max_{\substack{3\le m\le(\log_2 Q)^7\\
              \xi\bmod m\ {\rm primitive,\ odd}}}
 \frac{\sqrt m}{\pi\varphi(m)}
 \prod_{\substack{p\le\log Q\\p\nmid m}}U_p(\xi(p)).
\end{equation}
The same formula holds uniformly for $V_j(Q)$ whenever
\begin{equation}\label{eq:ranks}
 Q\exp\left(-\eta_g\frac{\log Q\log_3 Q}{\log_2 Q}\right)
 <j\le
 Q\exp\left(-K_g\frac{\log Q}{(\log_2 Q)^3}\right)
\end{equation}
for suitable constants $\eta_g,K_g>0$.
\end{theorem}

Write $\mathcal P_g(Q)$ for the maximum in \eqref{eq:finite},
without the factor $1+o(1)$. More precisely, we prove that for
some $\varepsilon_Q>0$ tending to zero,
\begin{align}
 \#\left\{\chi\in\mathcal F_g(Q):
 \frac{M(\chi)}{\sqrt q}>(1+\varepsilon_Q)\mathcal P_g(Q)\right\}
 &\le Q\exp\left(-\eta_g\frac{\log Q\log_3 Q}{\log_2 Q}\right),
 \label{eq:countup}\\
 \#\left\{\chi\in\mathcal F_g(Q):
 \begin{array}{c}q\ {\rm squarefree},\\[-2pt]
 M(\chi)/\sqrt q\ge(1-\varepsilon_Q)\mathcal P_g(Q)
 \end{array}\right\}
 &\ge Q\exp\left(-K_g\frac{\log Q}{(\log_2 Q)^3}\right).
 \label{eq:countdown}
\end{align}

\introheading{Explicit bounds}{Theorem 2. Explicit bounds}
The constant obtained by optimizing the auxiliary conductor is
\[
 c_g=\frac{\e^{\gamma-1/4}}{\pi}
       \left(\frac{3g}{4\pi\sin(\pi/g)}\right)^{1/4}.
\]
\begin{theorem}\label{thm:main}
For every sufficiently large $Q$, unconditionally,
\begin{equation}\label{eq:lower}
 V_J(Q)\ge
 \bigl(c_g-o(1)\bigr)
 \frac{(\log_2 Q)^{1-\delta_g}
       (\log_5 Q)^{\delta_g}}{(\log_3 Q)^{1/4}} .
\end{equation}
Assume GRH for Dirichlet $L$-functions. Then
\begin{equation}\label{eq:upper}
 V_J(Q)\le
 \bigl(2^{\delta_g}c_g+o(1)\bigr)
 \frac{(\log_2 Q)^{1-\delta_g}
       (\log_5 Q)^{\delta_g}}{(\log_3 Q)^{1/4}}
\end{equation}
and
\begin{equation}\label{eq:ratio}
 \frac{V_1(Q)}{V_J(Q)}\le 2^{1-\delta_g}+o(1).
\end{equation}
In particular,
\begin{equation}\label{eq:top}
 V_1(Q)\le
 \bigl(2c_g+o(1)\bigr)
 \frac{(\log_2 Q)^{1-\delta_g}
       (\log_5 Q)^{\delta_g}}{(\log_3 Q)^{1/4}} .
\end{equation}
\end{theorem}

For $g=3$ we have $\delta_3=1-3\sqrt3/(2\pi)$. The coefficients in
\eqref{eq:lower}, \eqref{eq:upper} and \eqref{eq:top} are, respectively,
\[
 c_3\simeq 0.421050,\qquad 2^{\delta_3}c_3\simeq0.474694,\qquad
 2c_3\simeq0.842100 .
\]
The factor in \eqref{eq:ratio} is $2^{1-\delta_3}=1.773984\ldots$.
Proposition~\ref{prop:criterion} characterizes attainment of
\eqref{eq:upper} and gives a necessary condition for attaining
\eqref{eq:top}.

\clearpage
\introheading{The conjectural maximum}{Conjecture 1. The maximum}
At least $J$ characters reach the threshold in \eqref{eq:lower}.
We conjecture that even the largest normalized sum has the same
leading term.

\begin{conjecture}\label{conj:maximum}
For each fixed odd integer $g\ge3$, as $Q\to\infty$,
\[
 V_1(Q)
 =\max_{\chi\in\mathcal F_g(Q)}\frac{M(\chi)}{\sqrt q}
 =\bigl(c_g+o(1)\bigr)
       \frac{(\log_2 Q)^{1-\delta_g}(\log_5 Q)^{\delta_g}}
            {(\log_3 Q)^{1/4}} .
\]
\end{conjecture}

By \eqref{eq:lower} and $V_J(Q)\le V_1(Q)$ this would imply
$V_1(Q)\sim V_J(Q)\sim\mathcal P_g(Q)$, and \eqref{eq:countdown}
would give the same asymptotic for $V_1^{\rm sf}(Q)$. The relation
$V_1(Q)\sim V_J(Q)$ alone would leave the leading constant undetermined.
For comparison, in the unrestricted problem Granville and
Soundararajan \cite[Theorem~6 and Conjecture~1]{GS} obtained the GRH
upper constant $2\e^\gamma/\pi$ for $M(\chi)/(\sqrt q\log_2 q)$ and
conjectured the constant $\e^\gamma/\pi$. The fixed-order problem
has a smaller scale, and the factor of two in \eqref{eq:top} comes
from two separate estimates.

\smallskip\noindent\textit{Why the constant should be $c_g$.}
In bounding $V_1(Q)$ we truncate the twisted prime sum at
$(\log Q)^2(\log_2 Q)^{24}$. Its logarithm is asymptotic to
$2\log_2 Q$, giving the factor $2^{1-\delta_g}$ in \eqref{eq:ratio}.
For the auxiliary character of conductor $m$ we use the cutoff
$w=(\log(3m))^2(1+\log_2(3m))^7$. In the optimizing range
$m\asymp_g\sqrt{\log_3 Q}$, we have
\[
 \log w\sim2\log_2 m\sim2\log_5 Q.
\]
This accounts for the other factor $2^{\delta_g}$ in \eqref{eq:upper}.

\smallskip\noindent\textit{A sufficient hypothesis.}
Put $z(k)=(\log k)(\log_2 k)^{100}$. Suppose in addition
that, uniformly for all nonprincipal characters $\nu\bmod k$
as $k\to\infty$, we have
\begin{equation}\tag{H}\label{hyp:primes}
 \max_{z(k)\le u\le v\le(\log k)^{25}}
 \left|\sum_{u<p\le v}\frac{\nu(p)}p\right|
 \ll(\log_2 k)^{-11}.
\end{equation}
We do not know how to prove \eqref{hyp:primes} under GRH.
To motivate it, replace $\nu(p)$ at primes $p\nmid k$ by independent
uniform elements of its image, keeping the zeros at $p\mid k$.
The variables have mean zero. As $\sum_{p>z(k)}p^{-2}\ll1/z(k)$,
the exponential moment bound for their real and imaginary parts
gives probability
\[
 \ll\exp\!\left\{-c\log k\,(\log_2 k)^{78}\right\}
\]
of exceeding $(\log_2 k)^{-11}$ on a fixed interval, for some $c>0$.
This permits a union bound over the characters and all possible
prime endpoints in \eqref{hyp:primes}.

Here is how GRH and \eqref{hyp:primes} together would imply
Conjecture~\ref{conj:maximum}. First take $y=2z(Q)$ and $y_1=(\log Q)^{24}$.
For $r\le(\log y)^6$ and $\psi\bmod r$, the character $\chi\psi$
modulo $qr$ is nonprincipal and $z(qr)\le y$. Hence
\eqref{hyp:primes} gives \eqref{eq:b}, while Lemma~\ref{lem:prime}
gives \eqref{eq:a} under GRH. Since $\log y\sim\log_2 Q$,
Section~\ref{sec:opt} and \eqref{eq:Plower} then give
$V_1(Q)\le(1+o(1))\mathcal P_g(Q)$.

Next take $k=m$ and $\nu=\xi^{gj}$ for each $j$ not divisible by
$h=\ord(\xi^g)$. For large $m$, $z(m)<w<(\log m)^{25}$.
By the absolutely convergent Fourier expansion in
Section~\ref{sec:local}, \eqref{hyp:primes} gives
\[
 \sum_{\substack{z(m)<p\le w\\p\nmid m}}
       \frac{P(\xi(p)^g)-a_h}{p}=o(1)
\]
uniformly in odd primitive $\xi\bmod m$. By Mertens' theorem and
$\sum_{p\mid m,\,p>z(m)}1/p=o(1)$, we may replace $w$ by $z(m)$
in \eqref{eq:optimization}. Now $\log z(m)\sim\log_5 Q$ in the
optimizing range, so the same maximization gives $c_g$ in place of
$2^{\delta_g}c_g$. The lower bound \eqref{eq:lower} completes the
conditional argument.

\clearpage
\introheading{The distribution relative to a high order statistic}{Theorem 3. Ranks and tail probabilities}
The finite maximum in \eqref{eq:finite} makes sense with any sufficiently
large real number $x$ in place of $Q$. Thus $\mathcal P_g(x)$ uses primes
up to $\log x$ and auxiliary conductors up to $(\log_2 x)^7$.
As the rank increases past $J$, both cutoffs can decrease.

\begin{theorem}\label{thm:ranks}
Unconditionally, for a suitable $\eta_g>0$, we have
\begin{equation}\label{eq:moving}
 V_j(Q)=(1+o(1))\mathcal P_g\!\left(\frac{N_g(Q)}j\right)
\end{equation}
uniformly for integers $j$ satisfying
\[
 Q\exp\left(-\eta_g\frac{\log Q\log_3 Q}{\log_2 Q}\right)<j,
 \qquad j=o(N_g(Q)).
\]
In particular, for fixed $0<s<1$,
\begin{equation}\label{eq:power}
 \frac{V_{\lfloor Q\exp(-(\log Q)^s)\rfloor}(Q)}{V_J(Q)}
       =s^{1-\delta_g}+o(1).
\end{equation}
For fixed $0<t<1$,
\begin{equation}\label{eq:distribution}
 \#\left\{\chi\in\mathcal F_g(Q):
       \frac{M(\chi)}{\sqrt q}>tV_J(Q)\right\}
 =Q\exp\!\left\{-(\log Q)^{\,t^{1/(1-\delta_g)}+o(1)}\right\}.
\end{equation}
These assertions also hold when the family, its size and all ranks
are restricted to squarefree conductors.
\end{theorem}

Uniformity in \eqref{eq:moving} means that the error tends to zero
uniformly up to $j\le N_g(Q)/L(Q)$ for any $L(Q)\to\infty$.
In \eqref{eq:power} and \eqref{eq:distribution} the errors are uniform
on compact subintervals of $(0,1)$. If $A$ denotes the count in
\eqref{eq:distribution}, its precise logarithmic content is
\[
 \frac{\log_2(Q/A)}{\log_2 Q}\longrightarrow t^{1/(1-\delta_g)}.
\]
At $s=1$ the rank in \eqref{eq:power} is $1$, outside the range of
\eqref{eq:moving}. Likewise, \eqref{eq:distribution} does not cover $t=1$.

\introheading{Absolute thresholds}{Corollary 1. Absolute thresholds}
To compare different families at the same threshold, write
$\Phi_g(Q,V)$ for the proportion of characters in the family
under consideration with $M(\chi)/\sqrt q>V$.

\begin{corollary}\label{cor:absolute}
Let $V\to\infty$ with $V<V_J(Q)$ for the chosen dyadic family,
either all of $\mathcal F_g(Q)$ or its squarefree subfamily.
Then unconditionally
\[
 \Phi_g(Q,V)=
 \exp\!\left\{-\exp\!\left[
 V^{1/(1-\delta_g)}(\log V)^{1/(4(1-\delta_g))+o(1)}
 \right]\right\}.
\]
In particular this holds, for any fixed $0<\varepsilon<c_g$, throughout
the range
\[
 V\to\infty,\qquad
 V\le(c_g-\varepsilon)
 \frac{(\log_2 Q)^{1-\delta_g}(\log_5 Q)^{\delta_g}}{(\log_3 Q)^{1/4}} .
\]
In this explicit range the same estimate holds for primitive
characters of order $g$ with $q\le Q$, with or without the
squarefree restriction.
\end{corollary}

Section~\ref{sec:absolute} gives more precise bounds for
$\log_2(1/\Phi_g(Q,V))$, including explicit constants under GRH.
The strict inequality $V<V_J(Q)$ ensures that at least $J$
characters exceed $V$, even when several ranks have the same value.

\clearpage
\subsection*{Comparison with the cubic case}
When $g=3$, squarefree conductors are exactly those coprime to $3$.
Indeed a cubic character can ramify at $3$ only with local conductor
$9$, and at every other prime the conductor exponent is at most one.
For this family with $q\le Q$, Lamzouri and Nath
\cite[Theorem~1.1 and Remarks~1.2--1.3]{LN} obtained the same
form of the tail estimate for
\[
 C_0\le V\le(\log_2 Q)^{1-\delta_3}(\log_3 Q)^{-1/4-\varepsilon}
\]
and a lower bound in a larger range. For growing $V$,
Corollary~\ref{cor:absolute} raises the upper endpoint by a factor
of order $(\log_3 Q)^\varepsilon(\log_5 Q)^{\delta_3}$
and extends the estimate to every fixed odd order.

Their Theorem~2.2 allows a completely multiplicative coefficient
and a further twist by $n^{it}$. Its exceptional set bound
$Q\exp(-b_3y/\log y)$ at $y=\log Q/(b_2\log_2 Q)$ still exceeds $J$.
For our dyadic family and truncation, \eqref{eq:countup} gives $o(J)$
exceptions. To handle higher orders, Lemma~\ref{lem:moment}
separates primes by local order and treats each ideal class
individually. This avoids the class number obstruction discussed
in \cite[Remark~1.3]{LN}. For the families of characters modulo a
prime and of quadratic characters see also Dong, Wang, Zhang and
Zhao \cite{DWZZ}.

\introheading{An unconditional pointwise bound}{Theorem 4. An unconditional pointwise bound}
For an individual character of fixed odd order, Lamzouri and
Mangerel \cite[Theorem~1.1]{LM} proved unconditionally that
\[
 \frac{M(\chi)}{\sqrt q}
 \ll_{g,\varepsilon}
 (\log q)^{1-\delta_g}(\log_2 q)^{-1/4+\varepsilon}
\]
for any fixed $\varepsilon>0$. Our last theorem replaces the
factor $(\log_2 q)^\varepsilon$ by $(\log_3 q)^{\delta_g}$.

\begin{theorem}\label{thm:uncond}
For every fixed odd integer $g\ge3$ and every primitive character
$\chi$ of order $g$ and sufficiently large conductor $q$, we have
unconditionally
\[
 M(\chi)\ll_g\sqrt q\,
 \frac{(\log q)^{1-\delta_g}(\log_3 q)^{\delta_g}}
      {(\log_2 q)^{1/4}} .
\]
\end{theorem}

The proof treats the powers of the auxiliary character $\xi^g$
according to their order. The classical zero-free region controls
all non-real powers. For the quadratic power, a possible exceptional
zero prevents us from arguing in the same way. The corresponding
Fourier coefficients have total absolute value $O_g(h^{-2})$,
where $h=\ord(\xi^g)$. The loss in the mean projection computed
above then absorbs the error from this power.

\subsection*{Outline of the proof}
Sections~\ref{sec:local}--\ref{sec:arc} reduce the Fourier expansion
to one primitive twist and retain the leading constant at a variable
cutoff. Sections~\ref{sec:bulk} and~\ref{sec:cond} establish the
exceptional set and pointwise truncations. Section~\ref{sec:opt}
compares them and bounds $\mathcal P_g(Q)$ under GRH.
Sections~\ref{sec:aux}--\ref{sec:attain} give the lower bounds and
complete the proofs of Theorems~\ref{thm:finite} and~\ref{thm:main}.
Section~\ref{sec:distribution} proves Theorem~\ref{thm:ranks}.
Section~\ref{sec:criterion} relates attainment of the GRH bound to
extreme values of $L(1,\xi^g)$. Sections~\ref{sec:uncond}
and~\ref{sec:absolute} prove Theorem~\ref{thm:uncond}
and Corollary~\ref{cor:absolute}, respectively.

\clearpage
\section{The local maximum and the cost of finite order}\label{sec:local}
For an odd primitive character $\xi$ of conductor $m$, write
\[
 \mathcal E_\xi(t)=\prod_{\substack{p\le t\\p\nmid m}}U_p(\xi(p)).
\]
Let $\mu_g$ be the group of $g$th roots of unity. For
$\chi\in\mathcal F_g(Q)$ we shall compare truncated sums of
$f=\chi\overline\xi$ with $\mathcal E_\xi$.
For a unit complex number $v$ put
$P(v)=\cos(\operatorname{Arg}(v)/g)$, with principal argument in
$(-\pi,\pi]$. For $|u|=1$ we have
\[
 \max_{\zeta\in\mu_g\cup\{0\}}\Re(\zeta\overline u)=P(u^g).
\]
Direct integration gives the absolutely convergent Fourier expansion
\[
 P(v)=\sum_{j\in\Z}\widehat P(j)v^j,\qquad
 \widehat P(0)=1-\delta_g,\qquad
 \widehat P(j)=\frac{(-1)^{j+1}(1-\delta_g)}{g^2j^2-1}\quad(j\ne0).
\]
For even $h\ge2$ the average of $P$ on $\mu_h$ is
\begin{equation}\label{eq:ah}
 a_h=\sum_{h\mid j}\widehat P(j)
 =\frac{\sin(\pi/g)}{h}\cot\frac{\pi}{gh}
 =1-\delta_g-\frac{\pi\sin(\pi/g)}{3gh^2}+O_g(h^{-4}).
\end{equation}
The cotangent identity follows by summing a finite geometric progression.
It already occurs in Granville and Soundararajan
\cite[proof of Lemma~3.2, p.~365]{GS}. See also Mangerel
\cite[Lemma~2.2]{Man}. Since $\widehat P(kh)<0$ for every $k\ne0$,
summing the negative coefficients gives
\[
 \frac12\le a_h\le1-\delta_g-\frac{\pi\sin(\pi/g)}{3gh^2}.
\]
On any rotation of $\mu_h$ the average is $1-\delta_g+O_g(h^{-2})$,
uniformly in the rotation.

Let $3\le m\le(\log y)^7$ and $h=\ord(\xi^g)$, which is even.
For $p>2$ and $p\nmid m$,
$\log U_p(\xi(p))=P(\xi(p)^g)/p+O(1/p^2)$. Moreover
$1\le U_p(v)\le(1-1/p)^{-1}$ for every $p$. For the lower bound
take a root with $\Re(\zeta\overline v)\ge\cos(\pi/g)\ge1/2$.
For the upper bound in the extra branch at two use
$|1-z|\le |2-z|$ when $|z|\le1$. We will use the following bound, which keeps the contribution of
two together with the Euler factor it modifies. For every $t\ge2$,
\begin{equation}\label{eq:two}
 \max\{1,|1-f(2)|\}
 \prod_{p\le t}|1-f(p)/p|^{-1}
 \le \prod_{\substack{p\le t\\p\nmid m}}U_p(\xi(p)).
\end{equation}
Indeed if $2\nmid m$ and $\chi(2)\ne0$, take $\zeta=\chi(2)$ in
the definition of $U_2$. If $f(2)=0$, the contribution at two on
the left is one, as required. All other factors are bounded separately.

For $v\ge u\to\infty$, $m\le(\log u)^{16}$ and $|\omega|=1$,
the Siegel--Walfisz theorem and partial summation give
\begin{equation}\label{eq:proj}
 \sum_{\substack{u<p\le v\\p\nmid m}}\frac{P(\omega\,\xi(p)^g)}p
 =\left(\sum_{h\mid j}\widehat P(j)\omega^j\right)
 \sum_{\substack{u<p\le v\\p\nmid m}}\frac1p
 +O_g((\log u)^{-3}).
\end{equation}
Indeed all nonprincipal powers have this error uniformly, and
$\sum_j|\widehat P(j)|<\infty$. In particular, uniformly for
$v\ge u\ge y^{1/(\log_2 y)^{10}}$ and $m\le(\log y)^7$,
\begin{equation}\label{eq:prod}
 \frac{\mathcal E_\xi(v)}{\mathcal E_\xi(u)}
 =(1+o(1))\left(\frac{\log v}{\log u}\right)^{a_h}.
\end{equation}
Next apply \eqref{eq:proj} with $u=(\log y)\exp(m^{1/16})$ and
$v=y$. For large $y$ we have $u>m$ and
$\log(\log y/\log u)\ge\tfrac13\log_2 y$.
Mertens' product through $u$ with the primes dividing $m$ omitted
therefore gives
\begin{equation}\label{eq:coarse}
 \frac{\sqrt m}{\varphi(m)}\mathcal E_\xi(y)
 \ll_g \frac{(\log y)^{1-\delta_g}}{\sqrt m}
       (\log_2 y+m^{1/16})^{\delta_g}
       \exp\left(-\frac{\pi\sin(\pi/g)\log_2 y}{9gh^2}\right).
\end{equation}
For $h\le\log_3 y$ the exponential beats every negative power of
$\log_2 y$, while $(\log_2 y+m^{1/16})^{\delta_g}/\sqrt m
\ll_g(\log_2 y)^{\delta_g}$. Hence in this range
\[
 \frac{\sqrt m}{\varphi(m)}\mathcal E_\xi(y)
 =o\left(\frac{(\log y)^{1-\delta_g}}{(\log_2 y)^{1/4}}\right).
\]

\section{Keeping the constant at a variable cutoff}\label{sec:cut}
Write $P^+(n)$ for the largest prime factor of $n$, with $P^+(1)=1$. We first record a coarse estimate,
used only to discard small contributions. The supremum over $v$ in
this estimate is important. Mangerel \cite{GoldConj} constructed a
bounded completely multiplicative function for which the corresponding
bound using only the endpoint, even with an additive constant, fails.

\begin{lemma}\label{lem:mv}
For any completely multiplicative $a$ with $|a|\le1$, uniformly in
$U\ge1$ and $t\ge3$,
\[
 \left|\sum_{\substack{n\le U\\P^+(n)\le t}}\frac{a(n)}n\right|
 \ll\sup_{2\le v\le t}\exp\left(\Re\sum_{p\le v}\frac{a(p)}p\right)=:A(t).
\]
For $a=f$ the right-hand side is $O(\mathcal E_\xi(t))$.
\end{lemma}
\begin{proof}
Put $a_t(n)=a(n)\mathbf 1_{P^+(n)\le t}$ and
$G(s)=\sum_{n\ge1}a_t(n)n^{-s}=\prod_{p\le t}(1-a(p)p^{-s})^{-1}$
for $\Re s>1$. Apply the Montgomery--Vaughan inequality in
\cite[Theorem~6.1, arXiv version]{LM} to $a_t$ with parameter $1$
and $x=U\ge\e^2$. It bounds the modulus of the sum by a constant times
\[
 \frac1{\log U}\int_{1/\log U}^1
 \left(\sum_{k\in\Z}\max_{\substack{\alpha\le\sigma\le1\\|v-k|\le1/2}}
 \left|\frac{G(1+\sigma+iv)}{\sigma+iv}\right|^2\right)^{1/2}
 \frac{d\alpha}{\alpha}.
\]
The terms $k\ne0$ contribute $O(1/\alpha)$ inside the integral after
the square root, by $|G|\le\zeta(1+\sigma)$. For $|v|\le1/2$ put
$D=\min(\log t,1/\max(\sigma,|v|))$. For $p\le\e^D$ dropping the
factor $p^{-\sigma-iv}$ in the linear term of $\log G$ costs
$O((\sigma+|v|)D)=O(1)$. Higher prime powers cost $O(1)$.
If $D<\log t$, the remaining linear terms are at most
$\log(1/(D\sigma))+O(1)$ in modulus by Mertens' theorem up to
$\e^{1/\sigma}$ and partial summation thereafter. In this case
$1/D\le|\sigma+iv|$. Thus $|G(1+\sigma+iv)|\ll A(t)/(D\sigma)$
when $D<\log t$, and $|G(1+\sigma+iv)|\ll A(t)$ otherwise. In
both cases the central quotient is $\ll A(t)/\alpha$. Since $A(t)\gg1$
and $(\log U)^{-1}\int_{1/\log U}^1\alpha^{-2}\,d\alpha\le1$,
this proves the assertion for $U\ge\e^2$. Bounded $U$ are immediate.
For $a=f$ and $2\le v\le t$ the absolutely convergent contribution
of the higher prime powers gives
\[
 \exp\left(\Re\sum_{p\le v}\frac{f(p)}p\right)
 \ll\prod_{p\le v}|1-f(p)/p|^{-1}\le\mathcal E_\xi(v)\le\mathcal E_\xi(t).\qedhere
\]
\end{proof}

\begin{proposition}\label{prop:cut}
Suppose $m\le(\log y)^7$ and $h=\ord(\xi^g)>\log_3 y$. Then,
uniformly for $T\ge1$,
\begin{equation}\label{eq:cut}
 \max\{1,|1-f(2)|\}
 \left|\sum_{\substack{n\le T\\P^+(n)\le y}}\frac{f(n)}n\right|
 \le (1+o(1))\prod_{\substack{p\le y\\p\nmid m}}U_p(\xi(p)).
\end{equation}
\end{proposition}
\begin{proof}
If $T\le y^{1/\log_2 y}$, apply Lemma~\ref{lem:mv} with
$t=y^{1/\log_2 y}$. The factor at two is at most two and
\eqref{eq:prod} gives
\[
 \frac{\mathcal E_\xi(y^{1/\log_2 y})}{\mathcal E_\xi(y)}
 =(1+o(1))(\log_2 y)^{-a_h}=o(1).
\]
We may therefore suppose $T>y^{1/\log_2 y}$. Choose $z$ and the
cutoff for the large-prime part by
\[
 z=y^{1/(\log_2 y)^{10}},\qquad
 b_0=\log T-(\log z)(\log_2 y)^2
     =\log T-\frac{\log y}{(\log_2 y)^8}.
\]
Let $\mathcal D$ consist of the positive integers supported on
$(z,y]$, including 1. Mertens' theorem gives
$\sum_{d\in\mathcal D}1/d\ll\log y/\log z=(\log_2 y)^{10}$.
For $u\ge\log y/(2\log_2 y)$ and $v\ge0$,
\begin{equation}\label{eq:shell}
 \sum_{\substack{d\in\mathcal D\\u\le\log d\le u+v}}\frac1d
 \ll \frac{1+v}{u}(\log_2 y)^{10}.
\end{equation}
Indeed, insert $1\le(\log d)/u$, expand
$\log d=\sum_{p^j\mid d}\log p$ and fix $d/p^j$. The sum of
$(\log p)/p^j$ over the resulting interval of logarithmic length
$v$ is $O(1+v)$ by Mertens' estimate for $j=1$ and absolute
convergence for $j\ge2$.

Factor each $y$-smooth $n$ uniquely as $ad$, where $P^+(a)\le z$
and $d\in\mathcal D$. For $\log d\le b_0$ we have
$T/d\ge z^{(\log_2 y)^2}$. Completing the sum over $a$ costs at most
\[
 \sum_{\substack{P^+(a)\le z\\a>z^{(\log_2 y)^2}}}\frac1a
 \le \e^{-(\log_2 y)^2}
       \prod_{p\le z}(1-p^{-1+1/\log z})^{-1}
 \ll (\log z)\e^{-(\log_2 y)^2},
\]
since $\sum_{p\le z}(p^{1/\log z}-1)/p\ll1$. Even after summing
over $d$ with weight $1/d$ this is $o(1)$. On the remaining
interval use Lemma~\ref{lem:mv} and \eqref{eq:shell}. Since
$b_0\ge\log y/(2\log_2 y)$,
\[
 \sum_{\substack{d\in\mathcal D\\ b_0<\log d\le\log T}}\frac1d
 \ll\frac{1+\log T-b_0}{\log y}(\log_2 y)^{11}
 \ll(\log_2 y)^3.
\]
It follows that
\begin{equation}\label{eq:split}
 \sum_{\substack{n\le T\\P^+(n)\le y}}\frac{f(n)}n
 =\prod_{p\le z}(1-f(p)/p)^{-1}
   \sum_{\substack{d\in\mathcal D\\\log d\le b_0}}\frac{f(d)}d
   +O\big((\log_2 y)^3\mathcal E_\xi(z)\big)+o(1).
\end{equation}

Group the primes in the last sum by the size of $\log p$. Up to an
additive $o(1)$ the sum over $d$ is
\[
 \sum_{0\le k\le(\log_2 y)^2}\frac1{k!}
 \sum_{\substack{z<p_1,\dots,p_k\le y\\ \sum_i\log p_i\le b_0}}
 \prod_{i=1}^k\frac{f(p_i)}{p_i}.
\]
Indeed, squarefree integers occur with their correct weight.
Repeated factors cost $O((\log_2 y)^{10}\sum_{p>z}p^{-2})=o(1)$.
For the discarded terms Mertens' theorem gives
\[
 \sum_{z<p\le y}\frac1p=10\log_3 y+o(1),\qquad
 \sum_{k>(\log_2 y)^2}\frac{1}{k!}
          \left(\sum_{z<p\le y}\frac1p\right)^k=o(1).
\]

Split $(\log z,\log y]$ into intervals $I$ of length at most one
by cutting at integers. Replace each $\log p_i$ in the constraint by
the left endpoint of its interval. The added tuples satisfy
$b_0<\log d\le b_0+(\log_2 y)^2$. For a given $d=\prod p^{e_p}$
their absolute weight is at most $1/(d\prod_p e_p!)\le1/d$.
By \eqref{eq:shell} their total weight is
$\ll(\log_2 y)^{13}/\log y=o(1)$. Taking absolute values after
summing within each interval and then dropping the constraint gives
\[
 \left|\sum_{\substack{d\in\mathcal D\\\log d\le b_0}}\frac{f(d)}d\right|
 \le\exp\left(\sum_I\left|\sum_{\log p\in I}\frac{f(p)}p\right|\right)+o(1).
\]
Choose $\theta_I$ to make the inner sum real and nonnegative after
multiplication by $\e^{i\theta_I}$. For $p\nmid m$,
$\Re(\e^{i\theta_I}f(p))\le P(\e^{-ig\theta_I}\xi(p)^g)$.
Since $m\le(\log y)^7\le(\log z)^{16}$ for large $y$,
\eqref{eq:proj} applies on every interval. It bounds the exponent by
\[
 (1-\delta_g+O_g(h^{-2}))\sum_{z<p\le y}\frac1p
 +O_g\left(\sum_{j\ge\lfloor\log z\rfloor}j^{-3}\right)
 =10(1-\delta_g)\log_3 y+o(1),
\]
since $(\log_3 y)/h^2=o(1)$. On the other hand, \eqref{eq:prod} gives
\[
 \frac{\mathcal E_\xi(y)}{\mathcal E_\xi(z)}
 =(1+o(1))(\log_2 y)^{10a_h}
 =(1+o(1))(\log_2 y)^{10(1-\delta_g)}.
\]
Multiply \eqref{eq:split} by $\max\{1,|1-f(2)|\}$ and apply
\eqref{eq:two} to the Euler product through $z$. The main term is
bounded in modulus by $(1+o(1))\mathcal E_\xi(y)$. Relative to
$\mathcal E_\xi(y)$, the boundary error in \eqref{eq:split} is
$\ll(\log_2 y)^{3-10a_h}\le(\log_2 y)^{-2}$. The error from
rotating the projection is $O_g((\log_3 y)/h^2)$ in the exponent.
Both estimates are uniform in $T$, proving \eqref{eq:cut}.
\end{proof}

\section{From additive phases to one primitive twist}\label{sec:arc}
Write $e(v)=\exp(2\pi i v)$. Suppose $Q<q\le2Q$ and
$y\to\infty$ with $y\le y_1\le q$ and $\log y_1\asymp\log y$.
We will arrange the following two estimates uniformly in $\alpha$
and in the indicated twists.
\begin{align}
 \sum_{\substack{n\le q\\P^+(n)>y_1}}
 \frac{\chi(n)e(n\alpha)}n&=O(1),\label{eq:a}\\
 \max_{\substack{r\le (\log y)^6,\ \psi\bmod r\\y\le u\le v\le y_1}}
 \left|\sum_{u<p\le v}\frac{\chi(p)\psi(p)}p\right|
 &\ll (\log y)^{-10}.\label{eq:b}
\end{align}
When $y_1=y$ the second estimate is vacuous.

The local factors below occur in Granville and Soundararajan
\cite[Lemma~6.5]{GS}. The reduction is related to the single-character formula of
Granville and Lamzouri \cite[Corollary~7.1]{GL} for logarithmically
weighted exponential sums on major arcs. We give the argument for the
difference of the two phases used here, tracking the same twist for
both signs and its local factor at two.

\begin{proposition}\label{prop:arc}
Let $\chi\in\mathcal F_g(Q)$ satisfy \eqref{eq:a} and \eqref{eq:b}.
For some odd primitive
$\xi$ of conductor $m\le(\log y)^6$ and some $1\le T\le q$,
\begin{equation}\label{eq:arc}
 \frac{M(\chi)}{\sqrt q}\le
 \frac{\sqrt m}{\pi\varphi(m)}\max\{1,|1-f(2)|\}
 \left|\sum_{\substack{n\le T\\P^+(n)\le y}}\frac{f(n)}n\right|
 +O\big((\log y)^{4/5}\big),
 \qquad f=\chi\bar\xi.
\end{equation}
If no twist is selected in the proof, the error term alone suffices.
\end{proposition}
\begin{proof}
Since $g$ is odd, $\chi(-1)=1$. Thus P\'olya's expansion \cite[(2.1)]{GS} and
\eqref{eq:a} bound $M(\chi)/\sqrt q$ by $O(1)$
plus $1/(2\pi)$ times the maximum modulus of
\[
 \sum_{\substack{n\le q\\P^+(n)\le y_1}}
 \frac{\chi(n)}n\{e(n\alpha)-e(-n\alpha)\}.
\]
We have conjugated the expression if necessary. Fix a maximizing
$\alpha$ and use the same approximation for both signs. Choose a reduced
fraction $b/r$ with
\[
 r\le\lfloor(\log y)^6\rfloor,\qquad
 |r\alpha-b|\le\frac1{\lfloor(\log y)^6\rfloor}.
\]
Apply Goldmakher \cite[Lemma~4.1]{Gold} to each sign. Since
$\lfloor(\log y)^6\rfloor\ge2(\log y_1)^4\log_2 y_1$, replacing
$\alpha$ by $b/r$ and the cutoff by $T=\min(q,|r\alpha-b|^{-1})$
costs $O(\log_2 y_1)=O(\log_2 y)$. For exact equality take $T=q$.
Here $q\ge y_1\ge\lfloor(\log y)^6\rfloor$ for large $y$, so $T\ge r$.
In particular, $y$ may tend to infinity arbitrarily slowly with $Q$.

We can also replace $y_1$ by $y$ with error $o(1)$. In the difference
write $n=ap$ with $p$ its largest prime factor. For fixed $a$ with $P^+(a)\le y_1$
the possible $p>y$ lie in an interval, with $p\ge P^+(a)$. Since $p>y>r$,
expand $e(\pm abp/r)$ on the units modulo $r$. Each of the
at most $r$ coefficients has modulus at most one, and $\chi$ times any
character modulo $r$ is nonprincipal since $r<q$.
By \eqref{eq:b} the cost is $\ll r (\log y)^{-10}\log y_1\ll(\log y)^{-3}$
after summing $1/a$.

\smallskip\noindent\textit{Selection.}
Group by $d=(n,r)$ and write $s=r/d$. As $d\le r<y$, each $d$
is $y$-smooth. The new expression is
\begin{equation}\label{eq:rat}
 \sum_{d\mid r}\frac{\chi(d)}d
 \sum_{\psi\bmod s} b_s(\psi)
 \sum_{\substack{n\le T/d\\P^+(n)\le y}}\frac{\chi(n)\overline{\psi(n)}}n,
 \qquad
 b_s(\psi)=\frac{\sum_{a\bmod s}\psi(a)(e(ab/s)-e(-ab/s))}{\varphi(s)} .
\end{equation}
Only odd $\psi$ occur, and $\sum_\psi|b_s(\psi)|^2\le4$. Select any odd
primitive character $\xi$ of conductor dividing $r$ with
\[
 \max_{|t|\le1}\Re\sum_{p\le y}\frac{\chi(p)\overline{\xi(p)}}{p^{1+it}}
 \ge \tfrac34\log_2 y.
\]
There is at most one. For two distinct candidates take maximizing $t_i$
and vectors $v_i=(\xi_i(p)p^{it_i}/\sqrt p)_{p\le y}$. Their cross
inner product satisfies $\Re\langle v_1,v_2\rangle\le C\log_3 y$.
Indeed, for nonprincipal $\nu$ modulo $r$ and $|t|\le2$,
\[
 \Re\sum_{p\le y}\frac{\nu(p)}{p^{1+it}}
 =\log |L(1+1/\log y+it,\nu)|+O(1)\le\log\log(3r)+O(1).
\]
The equality follows by Mertens' theorem and partial summation, and
the inequality by periodicity after summing to $r$. The two vectors
can be lifted to modulus $r$ at cost $O(\sum_{p\mid r}1/p)=O(\log_3 y)$.
Thus Cauchy--Schwarz against $(\chi(p)/\sqrt p)_{p\le y}$ gives
$\tfrac32\log_2 y\le(\sqrt2+o(1))\log_2 y$, a contradiction.

\smallskip\noindent\textit{Other characters.}
For each $s$ keep only odd characters, omit the selected lift if present and
denote this restricted sum by a prime. The recombined coefficients
$\sum_\psi' b_s(\psi)\overline{\psi(n)}$ are bounded by four by
orthogonality. We smooth the cutoff only after this recombination,
so that the error does not grow with the number of characters. Put
$U=\min(T/d,\exp((\log y)^2))\ge1$ since $T\ge r$.
Replacing $T/d$ by $U$ costs $O(1)$ since Rankin's trick gives
\[
 \sum_{\substack{n>\exp((\log y)^2)\\P^+(n)\le y}}\frac1n
 \le \frac1y\prod_{p\le y}(1-p^{-1+1/\log y})^{-1}
 \ll \frac{\log y}{y}.
\]

Take a Schwartz function $K$ of integral one whose Fourier transform
with kernel $\exp(-itv)$ is supported in $[-1,1]$. Replace the cutoff
by $W(\log n)$, where $W=\mathbf1_{[-1,\log U]}*K$. The error is
$O(1)$ since every unit interval in $\log n$ has bounded harmonic mass
and the smoothing errors decay quadratically away from the endpoints.
Also $\|\widehat W\|_1\ll\log(2+\log U)\ll\log_2 y$. It suffices to estimate
for $|t|\le1$ the sum $\sum_\psi' b_s(\psi)G_\psi(t)$, where
\[
 G_\psi(t)=\prod_{p\le y}(1-\chi(p)\overline{\psi(p)}p^{-1-it})^{-1}.
\]
Let $B_\psi(t)$ be the corresponding product up to $Z=(\log y)^{16}$.
Its recombined sum is $O(\log Z)$ by the bounded coefficients.
For every character in the primed sum we have
$|G_\psi|\ll (\log y)^{3/4}\log_2 y$, by the selection threshold and
$\exp(\sum_{p\mid s}1/p)\ll\log(3s)$. Also $|B_\psi|\ll\log_2 y$.
Using the Euler series to choose the logarithms gives
\[
 \log G_\psi-\log B_\psi
 =\sum_{Z<p\le y}\frac{\chi(p)\overline{\psi(p)}}{p^{1+it}}+O(1/Z).
\]
By orthogonality and the Brun--Titchmarsh inequality,
\[
 \sum_{\psi\bmod s}|\log G_\psi-\log B_\psi|^2
 \ll\varphi(s)\sum_{a\in(\Z/s\Z)^\times}
 \left(\sum_{\substack{Z<p\le y\\p\equiv a\bmod s}}\frac1p\right)^2
 +sZ^{-2}\ll(\log_2 y)^2.
\]
Indeed $Z\ge s^2$ and each inner sum is $O(\log_2 y/\varphi(s))$ by
partial summation. Integrating the exponential between the two
logarithms gives $|G_\psi-B_\psi|\le |\log G_\psi-\log B_\psi|\max(|G_\psi|,|B_\psi|)$.
It follows from Cauchy--Schwarz and $\sum_\psi|b_s(\psi)|^2\le4$ that
$\sum_\psi' b_s(\psi)G_\psi(t)\ll (\log y)^{3/4}(\log_2 y)^2$.
Fourier inversion costs $\ll\log_2 y$ and summing $1/d$ over $d\mid r$
costs $\ll\log_2 y$. The total error in \eqref{eq:rat} is therefore
\[
 \ll(\log y)^{3/4}(\log_2 y)^4\ll(\log y)^{4/5}.
\]

\smallskip\noindent\textit{The selected lifts.}
Put $l=r/m$. They occur for $d\mid l$ with $v=l/d$ and $s=mv$.
The induced Gauss sum formula gives
$b_s(\psi)=2\overline{\xi(b)}\tau(\xi)\mu(v)\xi(v)/\varphi(mv)$.
By inclusion-exclusion the inner sum for this lift is
\[
 \sum_{a\mid v}\frac{\mu(a)f(a)}a
 \sum_{\substack{n\le T/(da)\\P^+(n)\le y}}\frac{f(n)}n .
\]
Replacing $T/(da)$ by $T$ costs $O(1+\log r)$ per inner sum.
Since $|b_s|\le2$, the sum of these errors is
\[
 \ll (1+\log r)\sum_{d\mid l}\frac1d\sum_{a\mid l/d}\frac1a
 \ll(1+\log r)^3 .
\]
On extracting $2\overline{\xi(b)}\tau(\xi)/\varphi(m)$ the coefficient
left is
\[
 \sum_{dv=l}\frac{\chi(d)}d\,
 \frac{\varphi(m)\mu(v)\xi(v)}{\varphi(mv)}
 \prod_{p\mid v}(1-f(p)/p).
\]
At $p^a\parallel l$ its local factor is
\[
 \begin{cases}
 \chi(p)^a/p^a,&p\mid m,\\
 \displaystyle\frac{\chi(p)^{a-1}(\chi(p)-\xi(p))}{p^{a-1}(p-1)},
     &p\nmid m .
 \end{cases}
\]
Only $p=2$ can give modulus exceeding one, and then the modulus
is at most $|1-\chi(2)\overline{\xi(2)}|$. Thus the absolute value
of the entire coefficient is at most $\max\{1,|1-f(2)|\}$.
Together with $|\tau(\xi)|=\sqrt m$ this proves \eqref{eq:arc}.
For example, when $g=3$ and $\xi(2)=-1$, the two branches in $U_2$
give $1/\sqrt3$ and $2/3$ after multiplication by $1-1/2$.
For $g\ge5$ the ordinary branch, after this normalization, is at least
$(5-4\cos(\pi/g))^{-1/2}>2/3$, whereas the other branch is at most
$\max_{|z|=1}|1-z|/|2-z|=2/3$. Thus only $g=3$ needs both branches.
\end{proof}

\section{An unconditional truncation for a large family}\label{sec:bulk}
We now prove \eqref{eq:a} with $y_1=y=(\log Q)(\log_2 Q)^{100}$
outside the exceptional set of Theorem~\ref{thm:finite}. We then
shorten this cutoff to reach the ranks in Theorem~\ref{thm:ranks}.
We use the local description of odd-order characters. At an odd prime
$r\nmid g$ dividing the conductor, the local conductor is $r$ and
the exact local order $d>1$ divides both $g$ and $r-1$. This follows
from the structure of the units modulo prime powers. The conductor
at $r\mid g$ divides $r^{1+v_r(g)}$. The local character at two is trivial.
Write $q=q_0\prod_{1<d\mid g}q_d$, grouping the primes outside $g$
by local order, with $q_0\ll_g1$.

\subsection*{The number of available local characters}
Let $\tau(g)$ be the number of divisors of $g$. For a set $\mathcal D$
of divisors of $g$ greater than one, let $a_{\mathcal D}(v)$ count
primitive characters of squarefree conductor $v$ coprime to $g$
whose local order at every prime dividing $v$ belongs to $\mathcal D$. Include the trivial choice at $v=1$
and set the weight to zero on the other conductors. The weight is
multiplicative. Since the units modulo a prime are cyclic, we have
\[
 a_{\mathcal D}(p)=\sum_{\substack{e\in\mathcal D\\e\mid p-1}}\varphi(e)
 \quad(p\nmid g),\qquad 0\le a_{\mathcal D}(p)\le g.
\]
Mertens' theorem in the fixed progressions $1\bmod e$ gives
\begin{equation}\label{eq:mass}
 \prod_{u<p\le z}\left(1+\frac{a_{\mathcal D}(p)}p\right)
 \asymp_g\left(\frac{\log z}{\log u}\right)^{|\mathcal D|}
 \qquad(2\le u\le z).
\end{equation}
Indeed the sum of the linear terms is
$|\mathcal D|\log(\log z/\log u)+O_g(1)$.

Uniformly for $2\le u\le\log Q$, the sum of
$a_{\mathcal D}(v)/v$ over $v\le Q^{1/4}$ supported on
$u<p\le Q^{1/(100g)}$ is $\gg_g(\log Q/\log u)^{|\mathcal D|}$.
When $u\to\infty$ this still holds with the additional restriction
\begin{equation}\label{eq:avoid}
 \sum_{p\mid v}\frac1p\le u^{-1/2}.
\end{equation}
To see this, normalize the terms of the expanded product in
\eqref{eq:mass} with $z=Q^{1/(100g)}$ to have total mass one. Each prime
is selected with probability $a_{\mathcal D}(p)/(p+a_{\mathcal D}(p))$.
Consequently
\[
 \E\log v\le g\sum_{p\le Q^{1/(100g)}}\frac{\log p}p
       \le \frac{\log Q}{100}+O_g(1),\qquad
 \E\sum_{p\mid v}\frac1p\le g\sum_{p>u}p^{-2}\ll_g 1/u .
\]
Markov's inequality leaves at least half the mass. For
$\mathcal D=\varnothing$ the sole term is $v=1$.

For both the full family and its squarefree subfamily we obtain
\begin{equation}\label{eq:familysize}
 N_g(Q)\asymp_g N_g^{\rm sf}(Q)\asymp_g Q(\log Q)^{\tau(g)-2}.
\end{equation}
Indeed, take $\mathcal D$ to consist of all $\tau(g)-1$ possible
nontrivial orders. The sum of $a_{\mathcal D}(n)\log n$ for
$n\le2Q$ is bounded by
\[
 \sum_{v\le2Q}a_{\mathcal D}(v)\sum_{p\le2Q/v}g\log p
 \ll_g Q\sum_{v\le2Q}\frac{a_{\mathcal D}(v)}v
 \ll_g Q(\log Q)^{\tau(g)-1}.
\]
As $q_0\ll_g1$, we can divide by a constant multiple of $\log Q$
to get the upper bound. For the lower bound use the preceding
weighted sum with $u=2$. To each character of conductor $v$
adjoin a local character of order $g$ at a prime
$r\equiv1\bmod g$ in $(Q/v,2Q/v]$. There are
$\gg_g Q/(v\log Q)$ such primes by the prime number theorem in
progressions, uniformly for $v\le Q^{1/4}$. The prime $r$ is
uniquely determined as the largest conductor prime. This proves
the lower bound even for squarefree conductors.

\subsection*{Power residue symbols}
We record the form of reciprocity used both for the moment bound
and for the construction in Section~\ref{sec:realize}.
For any divisor $d>1$ of $g$ write $K=\mathbb Q(\mu_d)$ and
let $\om$ be its ring of integers. We use $N$ for the absolute norm.
For $0\ne\alpha\in\om$ with $\alpha\equiv1\bmod d^3\om$, put
\[
 \chi_{\alpha,d}(n)=\left(\frac{n}{(\alpha)}\right)_{d,K}
\]
on integers prime to $N\alpha$, extending it by zero elsewhere.
This is a Dirichlet character modulo $\operatorname{rad}(N\alpha)$,
since each prime ideal factor uses only the residue of $n$ at the
rational prime below it.

\begin{lemma}\label{lem:recip}
For every rational prime $p$ we have
\begin{equation}\label{eq:recip}
 \chi_{\alpha,d}(p)=
 \begin{cases}
  1,&p\mid d,\\
  \displaystyle\left(\frac{\alpha}{(p)}\right)_{d,K},&p\nmid d .
 \end{cases}
\end{equation}
For $p\nmid d$ the symbol on the second line, viewed as a function
of $\alpha\bmod p\om$, is onto $\mu_d$ on the unit group. Extended
by zero on nonunits, it has mean zero over the whole ring.
\end{lemma}
\begin{proof}
For $v\mid d$ we have $v(\alpha-1)\ge3v(d)>2v(d)$, so Hensel's
lemma at $1$ applied to $X^d-\alpha$ makes $\alpha$ a local $d$th
power. The archimedean places are complex. If $p\nmid dN\alpha$,
higher reciprocity \cite[Theorem~10.10.8]{Sharifi} therefore
interchanges $p$ and $\alpha$ without a correction factor.
When $p\mid d$, use the second assertion of the same theorem
with $a=1$, $b=\alpha$ and $c=p$. If $p\mid N\alpha$, both sides
of the second line vanish.

For $p\nmid d$ the prime $p$ is unramified and $\om/p\om$ is a
product of finite fields. The $d$th roots of unity remain distinct
in each of them. In a component of size $u$, the map
$x\mapsto x^{(u-1)/d}$ on its multiplicative group has image of
order $d$. Vary this component while keeping all others equal to
one. This proves surjectivity and hence the mean-zero assertion.
\end{proof}

\subsection*{A moment over all conductors in the interval}
Lamzouri \cite[Proposition~2.5]{Lam} obtained a high moment estimate
for a special family of characters of fixed order. For the full family
we separate the primes by local order and work in a fixed ideal class
at a time. This handles composite $g$ and requires no assumption on
the class numbers of the cyclotomic fields.

\begin{lemma}\label{lem:moment}
Let $\tau(g)$ denote the number of divisors of $g$, and take
$\kappa=1/(4\tau(g)\varphi(g))$. For $X\ge C_g$, any positive integer
$k$ with $(2X)^{2k}\le Q^\kappa$ and any coefficients $|b_p|\le1$
independent of $\chi$, we have
\[
 \sum_{\chi}\left|\sum_{X<p\le2X}\frac{b_p\chi(p)}p\right|^{2k}
 \ll_g N_g(Q)
 \left\{\left(\frac{Ck}X\right)^k+
                   \frac{(2X)^{2k}}{Q^\kappa}\right\}.
\]
Here $\chi$ runs over $\mathcal F_g(Q)$ and $C$ is an absolute constant.
\end{lemma}
\begin{proof}
For each character choose the least divisor $d>1$ of $g$ with
$q_d\ge Q^{1/(2\tau(g))}$. Such a divisor exists, since otherwise
$q=q_0\prod q_d\ll_g Q^{1/2}$. Fix $d$ and the complementary local
characters, of combined
conductor $v=q/q_d$, and write $U=2Q/v$. Their values can be absorbed
into $b_p$.

In $K=\mathbb Q(\mu_d)$ each local character of order $d$ at a
prime $r\mid q_d$ is $(\,\cdot\,/\mathfrak r)_{d,K}$ for a unique
degree-one prime ideal above $r$. Indeed $r$ splits completely and
conjugation gives all $\varphi(d)$ distinct powers of exact order $d$.
The product of these ideals is an ideal $\mathfrak a$ of norm $q_d$.
We describe how to bound a nonnegative moment over these ideals by
moments over finitely many boxes of algebraic integers.

For each ideal class fix an integral ideal $\mathfrak b$ in the
inverse class coprime to $d$. A generator $\alpha$ of
$\mathfrak a\mathfrak b$ can be chosen with every conjugate
$\ll_g U^{1/\varphi(d)}$ by the logarithmic unit lattice. Indeed,
subtract the mean logarithmic absolute value and translate the resulting
vector into a bounded fundamental domain. There are finitely many
invertible residues of $\alpha$ modulo $d^3\mathcal O_K$. For each
one choose a fixed integral lift $\beta$ of its inverse. Then
$\lambda=\beta\alpha\equiv1\bmod d^3\mathcal O_K$, with the same
size bound up to a fixed factor. Within each class and residue,
$\lambda$ determines $\mathfrak a$. Take $C_g$ larger than all prime factors of $g$ and of the norms
of these finitely many fixed ideals and multipliers, for all $d$.
For $p>X\ge C_g$ the local product at $p$ equals
\[
 \left(\frac{p}{\mathfrak a}\right)_{d,K}
 =\overline{\left(\frac{p}{(\beta)\mathfrak b}\right)_{d,K}}\,
    \left(\frac{\lambda}{(p)}\right)_{d,K}.
\]
This follows from \eqref{eq:recip} and $(\lambda)=(\beta)\mathfrak a\mathfrak b$,
including the case $p\mid q_d$ in which both sides are zero.
The first factor on the right is fixed in each class and residue
and can be absorbed into the coefficients.

For these fixed data the map from the relevant characters to the
chosen $\lambda$ is injective. Before expanding the moment, use the
nonnegativity of each $2k$th power of an absolute value to extend
the sum to the full box
\[
 |x_i|\le B_g U^{1/\varphi(d)}\quad(1\le i\le\varphi(d)),
 \qquad \lambda\equiv1\bmod d^3\om,
\]
where $x_i$ are integral basis coordinates of $\lambda$. This box
contains $O_g(U)$ points. Since $U\ge q_d\ge Q^{1/(2\tau(g))}$ and
$\varphi(d)\le\varphi(g)$, each coordinate progression contains
$\gg_g Q^{2\kappa}$ points, in particular at least $Q^\kappa$.

Let $P\le Q^\kappa$ be squarefree and supported on the primes in
the sum. As $(P,d)=1$, the count in each residue class modulo $P$
in a progression of length $L_i$ is $L_i/P+O(1)$. The total variation
distance from uniformity is $O(P/L_i)$ in this coordinate. The
distance for the product measure is bounded by the sum of the
coordinate distances. On $\om/P\om$ it is therefore
$O_g(P/Q^{2\kappa})$, which we weaken to $O_g(P/Q^\kappa)$.

Expand the moment. For each tuple of $2k$ primes take $P$ to be
the product of its distinct primes. Replacing the box average by
the uniform residue average costs $O_g(P/Q^\kappa)$ for that tuple
before the weights are applied. The sum of the absolute weights is
at most $(\sum_{X<p\le2X}1/p)^{2k}\le1$ for large $X$. The total
error in the average is therefore $O_g((2X)^{2k}/Q^\kappa)$.
Under uniform residues
the symbols at different primes are independent, have modulus at most
one and have mean zero by Lemma~\ref{lem:recip}. Indeed if $S_p$ denotes
the symbol at $p$, then for nonnegative $i,j$ with $i+j>0$,
\[
 \E(S_p^i\overline{S_p}^{\,j})
 =\mathbf 1_{d\mid i-j}\prod_{\mathfrak p\mid p}(1-1/N\mathfrak p).
\]
This follows by orthogonality on the units and vanishing elsewhere.
Hence every tuple containing a singleton vanishes. The sum of weights for the
remaining tuples is bounded by
\[
 \mathbb E\left(\sum_{X<p\le2X}\frac{Z_p}p\right)^{2k}
 \le (Ck/X)^k ,
\]
where the independent $Z_p$ equal $2$ with probability $1/3$ and
$-1$ otherwise. Indeed $\mathbb E Z_p=0$ and
$\mathbb E Z_p^j=(2^j+2(-1)^j)/3\ge1$ for every integer $j\ge2$.
Comparing the expanded sums term by term after taking absolute
values of the surviving weights proves the first bound. For the
last bound use
$\mathbb E\exp(tZ_p/p)\le \exp(Ct^2/p^2)$ and integrate the resulting
Gaussian tail, using $\sum_{p>X}p^{-2}\ll X^{-1}$. Multiplying
the bound for the average by the number of points in the box costs
$O_g(U)$, and the number of choices of $d$, ideal class and invertible
residue is bounded in terms of $g$. For fixed $d$ the complementary
characters away from $g$ have local orders among the divisors
$e>1$ of $g$ other than $d$. There are $\tau(g)-2$ such orders.
The part supported on primes dividing $g$ has $O_g(1)$ possibilities.
Thus \eqref{eq:mass} bounds the sum of $U=2Q/v$, with multiplicities,
by $O_g(Q(\log Q)^{\tau(g)-2})=O_g(N_g(Q))$.
\end{proof}

\begin{proposition}\label{prop:bulk}
With $y_1=y=(\log Q)(\log_2 Q)^{100}$, estimate \eqref{eq:a}
holds outside a set of at most
$Q\exp(-\eta_g\log Q\log_3 Q/\log_2 Q)$ characters.
\end{proposition}
\begin{proof}
Choose fixed $0<b<\min(\kappa/10,1/100)$ and
$0<a<b/1000$. For dyadic intervals $(X,2X]$ starting at $y$, up to
$X\le Q^a$, take $k=\lfloor b\log Q/\log X\rfloor$.
Here $k\ge1$ and $2k\log(2X)\le3b\log Q<\kappa\log Q$ for large $Q$.
We claim that outside the stated exceptional set, uniformly in
subintervals $I\subset(X,2X]$ and $\theta\in\mathbb R$,
\begin{equation}\label{eq:shortp}
 \left|\sum_{p\in I}\frac{\chi(p)e(p\theta)}p\right|\ll (\log X)^{-10}.
\end{equation}
Use Lemma~\ref{lem:moment} and Markov's inequality for all intervals
with integer cut points and an equally spaced mesh of $\lceil X^2\rceil$ points in
$\theta$ modulo one. The mesh costs $O(1/X)$ by differentiation.
There are $O(X^2)$ choices of endpoints, hence the union costs
$O(X^4)$ per scale. As $\log k\le\log_2 Q-\log_2 X+\log b$, the first
term in braces in Lemma~\ref{lem:moment}, after multiplication by
$(\log X)^{20k}$, is at most
\[
 \exp\{-k(\log X-\log_2 Q-19\log_2 X-O(1))\}.
\]
For $\log_2 Q+100\log_3 Q\le\log X\le2\log_2 Q$ the bracket is at least
$80\log_3 Q$ for large $Q$. This saves a factor
$\exp(-c b\log Q\log_3 Q/\log_2 Q)$, absorbing the mesh and all logarithms.
For $\log X>2\log_2 Q$ the bracket is at least $(\log X)/3$, and
$k\ge b\log Q/(2\log X)$, so $X^4\le Q^{4a}$ is harmless. The second
term including the mesh is $\ll Q^{4a+3b-\kappa+o(1)}$ since
$k\log_2 X=o(\log Q)$. Summation over the scales proves \eqref{eq:shortp}.

In \eqref{eq:a} first take $n\le Q^a$. Write $n=up$ with largest
prime $p>y$. For $p\in(X,2X]$ and fixed $u$ the range is an interval
and the phase is $e(pu\alpha)$. By \eqref{eq:shortp} its contribution
after summing over $u$ is at most
$O((\log X)^{-10})\sum_{P^+(u)\le 2X}1/u\ll (\log X)^{-9}$. The dyadic sum is $o(1)$.

For $n>Q^a$ we can add back the $y$-smooth terms at cost
$O((\log y)\exp(-a\log Q/\log y))$ by Rankin's trick with exponent $1/\log y$.
For $Q^a<n\le Q^{3/4}$ take dyadic pieces $(N,N']$ with $N'\le2N$,
cut at the two prescribed endpoints. For each fixed phase, raise
the sum on a piece to the integer power $k_0=\lceil 3/a\rceil$.
Its coefficients have modulus at most $\tau_{k_0}(l)/l$ and are
supported on $N^{k_0}<l\le(2N)^{k_0}$. As $k_0$ is fixed,
\[
 \sum_{l>N^{k_0}}\frac{\tau_{k_0}(l)^2}{l^2}\ll_{k_0}N^{-k_0+o(1)},
 \qquad N^{k_0}\ge Q^{ak_0}\ge Q^3.
\]
The multiplicative large
sieve \cite[Theorem~7.13]{IK} over all primitive characters of
conductor at most $2Q$ gives
\[
 \sum_{q\le2Q}\ \sum_{\chi\bmod q}^{*}
 \left|\sum_{N<n\le N'}\frac{\chi(n)e(n\alpha)}n\right|^{2k_0}
 \ll_{k_0}(Q^2+(2N)^{k_0})N^{-k_0+o(1)}=Q^{o(1)}.
\]
The derivative of a piece with respect to $\alpha$ is $O(N)$.
A mesh of spacing at most $1/(N(\log Q)^4)$ thus costs
$O((\log Q)^{-4})$ in approximation error and requires
$O(N(\log Q)^4)$ points. Markov's inequality at level
$(\log Q)^{-3}$ and a union bound over the meshes and dyadic pieces
give $O((\log Q)^{-3})$ on every piece uniformly in $\alpha$,
outside $Q^{3/4+o(1)}$ exceptions. This is negligible compared with the bound in \eqref{eq:countup}.
Finally, completion by
Gauss sums gives $\sum_{n\le u}\chi(n)e(n\alpha)\ll\sqrt q\log q$
uniformly for $u\le q$ and all real $\alpha$. Indeed the $q$
geometric sums at frequencies $\alpha+j/q$ have total modulus
$O(q\log q)$. Partial summation above $Q^{3/4}$ costs
$O(Q^{-1/4}\log Q)$. Decreasing $\eta_g$ if necessary absorbs all
exceptional sets into the bound in \eqref{eq:countup}.
\end{proof}

\subsection*{A cutoff depending on the rank}
We also need a truncation for a much larger exceptional set.
The following estimate has no lower bound on the rate of growth
of $R$. This is where the factor $N_g(Q)$ in Lemma~\ref{lem:moment}
is important.

\begin{proposition}\label{prop:shorter}
Let $R\to\infty$ with $R\le\log Q/(\log_2 Q)^2$.
For $y_1=y=R(\log R)^{100}$, estimate \eqref{eq:a} holds
outside a set of $o(N_g(Q)\e^{-R})$ characters, uniformly in this
range. The exceptional set may depend on $R$.
\end{proposition}
\begin{proof}
Put $Y=(\log Q)(\log_2 Q)^{100}$. By Proposition~\ref{prop:bulk}
and \eqref{eq:familysize}, the terms with $P^+(n)>Y$ are already
controlled outside $o(N_g(Q)\e^{-R})$ exceptions. To handle
$y<P^+(n)\le Y$, cover $(y,Y]$ by intervals $(X,2X]$ starting at
$X=y$ and doubling, with the last interval cut at $Y$.
Take $k=\lfloor R\rfloor$. We have
$2k\log(2Y)\ll R\log_2 Q=o(\log Q)$, as required by
Lemma~\ref{lem:moment}.

Use the same intervals and phase mesh as for \eqref{eq:shortp}.
After division by $N_g(Q)$, the number of exceptions to
\eqref{eq:shortp} at scale $X$
is at most a constant depending on $g$ times
\[
 X^4\left(\frac{C k(\log X)^{20}}X\right)^k
 +X^4\frac{(2X)^{2k}(\log X)^{20k}}{Q^\kappa}.
\]
The sum of the second terms is $Q^{-\kappa+o(1)}=o(\e^{-R})$.
For the first term, the ratio of its values at $2X$ and $X$ is
\[
 16\left(\frac{(1+\log 2/\log X)^{20}}{2}\right)^k
 \le16(3/4)^k\le\tfrac12
\]
for all sufficiently large $R$. Hence their sum satisfies
\[
 \sum_X X^4\left(\frac{C k(\log X)^{20}}X\right)^k
 \ll y^4\left(\frac{C k(\log y)^{20}}y\right)^k
 \le y^4\left(\frac{C'}{(\log R)^{80}}\right)^k=o(\e^{-R}).
\]
Summing geometrically avoids any loss depending on the number of
scales, which could be too large if $R$ grows slowly.

Outside this union of exceptional sets, write $n=ap$ with
$p=P^+(n)\in(y,Y]$. For fixed $a$ the conditions
$p\ge P^+(a)$ and $p\le q/a$ specify an interval in each scale,
and the phase is $e(pa\alpha)$. Applying \eqref{eq:shortp}
uniformly in both the interval and the phase gives a total cost
\[
 \ll\sum_{X}(\log X)^{-10}
       \sum_{P^+(a)\le2X}\frac1a
 \ll\sum_{X}(\log X)^{-9}\ll(\log y)^{-8}.
\]
This proves \eqref{eq:a} at the shorter cutoff, before any twist
has been selected.
\end{proof}

\section{Pointwise truncation under GRH}\label{sec:cond}
The exceptional set in Proposition~\ref{prop:bulk} is too large to
control $V_1$. To handle every character, we first truncate at $y_1$
with an additive phase and then use cancellation in multiplicative
twists to reach $y$. Throughout this section assume GRH and set
\[
 y=(\log Q)^2(\log_2 Q)^{24},\qquad y_1=(\log Q)^{24}.
\]

\begin{lemma}\label{lem:prime}
For any nonprincipal character $\nu$ modulo $k$, uniformly for
$v\ge u\ge2$, we have
\begin{equation}\label{eq:tail}
 \left|\sum_{u<p\le v}\frac{\nu(p)}p\right|
 \ll u^{-1/2}\log(ku).
\end{equation}
For every $\chi\in\mathcal F_g(Q)$, estimates \eqref{eq:a} and
\eqref{eq:b} hold with the above cutoffs.
\end{lemma}
\begin{proof}
By \cite[(5.1)]{GS}, the sum of $\nu(p)$ over $p\le x$ is
$\ll\sqrt{x}\log(kx)$ for $x\ge2$. Partial summation gives
\eqref{eq:tail}, since
$\int_u^\infty t^{-3/2}\log(kt)\,dt\ll u^{-1/2}\log(ku)$.
If $\psi$ is a character modulo $r\le(\log y)^6$, the character $\chi\psi$
modulo $qr$ is nonprincipal. Otherwise the primitive character
inducing $\overline\psi$ would have conductor $q>r$. Thus
\eqref{eq:tail} gives an upper bound
$\ll y^{-1/2}\log(qry)\ll(\log_2 Q)^{-12}\ll(\log y)^{-10}$ for the sums in \eqref{eq:b}.

For \eqref{eq:a}, use the GRH estimate of Granville and Soundararajan
\cite[Lemma~5.1]{GS} for primitive $\chi$, namely
\[
 \sum_{p\le x}\chi(p)e(p\theta)\ll x^{5/6}\log q
 \qquad(2\le x\le q,\ \theta\in\mathbb R).
\]
Every $n$ counted in \eqref{eq:a} has a unique representation $n=ap$
where $p=P^+(n)>y_1$. For fixed $a$ the conditions
$p\ge P^+(a)$ and $p\le q/a$ give an interval. Partial summation
on this interval with $\theta=a\alpha$ bounds the sum weighted by
$1/p$ by $O(y_1^{-1/6}\log q)$. Summation with weight $1/a$
gives $O(y_1^{-1/6}(\log q)^2)=o(1)$.
\end{proof}

\section{Comparing the truncations and optimizing the constant}\label{sec:opt}
\subsection*{The two cutoff lengths}
Let $x\to\infty$ with $x\le Q$. For the unconditional estimates we
use $y=(\log x)(\log_2 x)^{100}$, either with $x=Q$ as in
Proposition~\ref{prop:bulk} or with $x=\e^R$ as in
Proposition~\ref{prop:shorter}. In the pointwise estimate under GRH
we take $x=Q$ and $y=(\log x)^2(\log_2 x)^{24}$.
In both cases $m\le(\log y)^6\le(\log_2 x)^7$ and
$\log x\ge y^{1/(\log_2 y)^{10}}$ for large $x$. Thus
\eqref{eq:prod} gives
\[
 \frac{\mathcal E_\xi(y)}{\mathcal E_\xi(\log x)}
 =(1+o(1))\left(\frac{\log y}{\log_2 x}\right)^{a_h}
 =
 \begin{cases}
  1+o(1), &y=(\log x)(\log_2 x)^{100},\\
  2^{a_h}+o(1), &y=(\log x)^2(\log_2 x)^{24}.
 \end{cases}
\]
For $h\le\log_3 y$, Lemma~\ref{lem:mv} and \eqref{eq:coarse},
together with $\max\{1,|1-f(2)|\}\le2$, bound the main term of
\eqref{eq:arc} by $o((\log_2 x)^{1-\delta_g}/(\log_3 x)^{1/4})$.
For $h>\log_3 y$, the factor at two is included in
\eqref{eq:cut}, so the main term is at most
\[
 (1+o(1))\frac{\sqrt m}{\pi\varphi(m)}
 \prod_{\substack{p\le y\\p\nmid m}}U_p(\xi(p)).
\]
Since $1-\delta_g\ge3\sqrt3/(2\pi)>4/5$, the error
$O((\log y)^{4/5})$ is absorbed by the preceding little-oh bound.
Using Proposition~\ref{prop:arc} with the first cutoff gives
\begin{equation}\label{eq:bulkupper}
 \frac{M(\chi)}{\sqrt q}\le
 (1+o(1))\mathcal P_g(x)
 +o\left(\frac{(\log_2 x)^{1-\delta_g}}{(\log_3 x)^{1/4}}\right)
\end{equation}
outside the exceptional set of the corresponding proposition.
Both little-oh estimates are uniform in the stated ranges as $x\to\infty$. Using Lemma~\ref{lem:prime}
with the second cutoff and $a_h\le1-\delta_g$ gives, under GRH, for
every $\chi\in\mathcal F_g(Q)$,
\begin{equation}\label{eq:allupper}
 \frac{M(\chi)}{\sqrt q}\le
 (2^{1-\delta_g}+o(1))\mathcal P_g(Q)
 +o\left(\frac{(\log_2 Q)^{1-\delta_g}}{(\log_3 Q)^{1/4}}\right).
\end{equation}

\subsection*{The auxiliary character under GRH}
For the rest of this section assume GRH. For $3\le m\le(\log_2 Q)^7$
take
\[
 w=(\log(3m))^2(1+\log_2(3m))^7 .
\]
If $m\to\infty$ then \eqref{eq:tail} gives
\[
 \sup_{\substack{j\in\mathbb Z\\h\nmid j}}
 \left|\sum_{w<p\le\log Q}\frac{\xi(p)^{gj}}p\right|
 \ll\frac{\log(mw)}{\sqrt w}=o(1),
\]
where negative powers are interpreted by conjugation, including
at the primes dividing $m$. As $\sum_{p\mid m,\,p>w}1/p\ll
(\log m)/w=o(1)$, the absolutely convergent Fourier expansion of
$P$ gives
\[
 \sum_{\substack{w<p\le\log Q\\p\nmid m}}\frac{1-P(\xi(p)^g)}p
 =(1-a_h)\log\frac{\log_2 Q}{\log w}+o(1).
\]
Since $m\le(\log_2 Q)^7<\log Q$, Mertens' theorem gives
\[
 \prod_{\substack{p\le\log Q\\p\nmid m}}(1-1/p)^{-1}
 =(1+o(1))\e^\gamma\frac{\varphi(m)}m\log_2 Q.
\]
On dividing $\mathcal E_\xi(\log Q)$ by this product, each local
ratio through $w$ is at most one. The logarithm of the remaining
ratio is the negative of the preceding prime sum up to $O(1/w)$.
All logarithmic errors here are
$O_g(\log(mw)/\sqrt w+(\log m)/w+1/\log w)=o(1)$ uniformly as
$m\to\infty$. Since $\log_3 Q-\log_2 w>0$, the one-sided
bound immediately following \eqref{eq:ah} gives
\[
 (1-\delta_g-a_h)(\log_3 Q-\log_2 w)
 \ge \frac{\pi\sin(\pi/g)}{3gh^2}(\log_3 Q-\log_2 w).
\]
This holds for every even $h$, including those for which
$(\log_3 Q)/h^4$ is large. We obtain
\begin{equation}\label{eq:optimization}
\begin{aligned}
 \frac{\sqrt m}{\pi\varphi(m)}\mathcal E_\xi(\log Q)
 &\le (1+o(1))\frac{\e^\gamma}{\pi\sqrt m}
       (\log_2 Q)^{a_h}(\log w)^{1-a_h}\\
 &\le (1+o(1))\frac{\e^\gamma}{\pi\sqrt m}
       (\log_2 Q)^{1-\delta_g}(\log w)^{\delta_g}\\[-2pt]
 &\hspace{12mm}{}\times
 \exp\left(-\frac{\pi\sin(\pi/g)}{3gh^2}
                 (\log_3 Q-\log_2 w)\right).
\end{aligned}
\end{equation}

\subsection*{The maximizing conductor}
For bounded $m$ the left-hand side is $O_m((\log_2 Q)^{a_h})$
by \eqref{eq:proj} with a fixed sufficiently large lower endpoint.
Since $a_h<1-\delta_g$, this is negligible on the scale of
\eqref{eq:lower}. For $m>(\log_3 Q)^2$ use
$\log w\ll\log_4 Q$ and $1/\sqrt m<1/\log_3 Q$ in
\eqref{eq:optimization}, with the same conclusion.

When $m\le(\log_3 Q)^2$ we have $\log w\ll\log_5 Q$.
Using $h\le m$ in \eqref{eq:optimization} gives
\[
 \frac{\sqrt m\,\mathcal E_\xi(\log Q)}{\pi\varphi(m)}
 \frac{(\log_3 Q)^{1/4}}{(\log_2 Q)^{1-\delta_g}(\log_5 Q)^{\delta_g}}
 \ll_g
 \left(\frac{\log_3 Q}{m^2}\right)^{1/4}
 \exp\left(-\frac{\pi\sin(\pi/g)\log_3 Q}{6gm^2}\right).
\]
The right-hand side tends to zero if $m^2/\log_3 Q$ tends to zero
or infinity. Thus a contribution on the scale of \eqref{eq:lower}
requires $m\asymp\sqrt{\log_3 Q}$. Returning to the exponent in
\eqref{eq:optimization} then gives $h\asymp\sqrt{\log_3 Q}$ as well.

In this range $\log w\sim2\log_5 Q$ and $(\log_2 w)/h^2=o(1)$.
Since $h\le m$, the remaining maximization reduces to
\[
 \max_{t>0}\frac1{\sqrt t}
       \exp\left(-\frac{\pi\sin(\pi/g)\log_3 Q}{3gt^2}\right)
 =\left(\frac{3g}{4\e\pi\sin(\pi/g)\log_3 Q}\right)^{1/4}.
\]
Indeed the logarithmic derivative vanishes only at
\[
 -\frac1{2t}+\frac{2\pi\sin(\pi/g)\log_3 Q}{3gt^3}=0,
 \qquad t=2\sqrt{\frac{\pi\sin(\pi/g)}{3g}\log_3 Q}.
\]
Consequently
\begin{equation}\label{eq:Pupper}
 \mathcal P_g(Q)\le
 \bigl(2^{\delta_g}c_g+o(1)\bigr)
 \frac{(\log_2 Q)^{1-\delta_g}(\log_5 Q)^{\delta_g}}
      {(\log_3 Q)^{1/4}} .
\end{equation}
Here the factor $2^{\delta_g}$ comes from $\log w\sim2\log_5 Q$.
The separate factor $2^{1-\delta_g}$ in \eqref{eq:allupper} comes from
$\log y\sim2\log_2 Q$ in the pointwise truncation for $\chi$.

\section{An auxiliary character for the lower bound}\label{sec:aux}
We now work unconditionally. The conductor in the next lemma is
chosen at the maximum computed in Section~\ref{sec:opt}.

\begin{lemma}\label{lem:aux}
There is a prime $m$ with
\[
 m\sim 2\sqrt{\frac{\pi\sin(\pi/g)}{3g}\log_3 Q},
 \qquad (m-1,g)=1,
\]
and an odd character $\xi\bmod m$ of order $m-1$ such that for
suitable $\zeta_p^g=1$ with $\zeta_p=1$ for $p\mid g$,
\begin{equation}\label{eq:lowerprod}
 \prod_{p\le\log Q}\left|1-\frac{\zeta_p\overline{\xi(p)}}p\right|^{-1}
 =(\e^{\gamma-1/4}+o(1))(\log_2 Q)^{1-\delta_g}(\log_5 Q)^{\delta_g}.
\end{equation}
\end{lemma}
\begin{proof}
In this proof set $y=\log Q$ and
$M=2\sqrt{\pi\sin(\pi/g)\log_3 Q/(3g)}$.
We use the prime selection in
\cite[Lemma~4.5]{Man}. For each fixed $0<\varepsilon<1/2$ we can
choose $m\in((1-\varepsilon)M,M]$ with $2\parallel(m-1)$,
every odd prime divisor of $m-1$ exceeding $M^c$ for an absolute $c>0$,
and every nonprincipal $L(s,\nu)$ modulo $m$ zero-free in
\[
 \Re s>9/10,\qquad |\Im s|\le(\log m)^2.
\]
To detail the change of interval, sieve $p-1$ for primes $p\equiv3\bmod4$
in that interval by the odd primes below $M^{1/(3s)}$, with level
$M^{1/3}$ and a sufficiently large fixed $s$. For odd squarefree $d$
the count with $d\mid p-1$ has main term
$[\operatorname{Li}(M)-\operatorname{Li}((1-\varepsilon)M)]/(2\varphi(d))$,
since the two congruences specify one reduced class modulo $4d$. Bombieri--Vinogradov bounds the total remainder for
moduli $4d$ by $O(M/\log^{10} M)$, by subtraction at the two endpoints.
The fundamental lemma gives a lower bound
\[
 \gg\frac{\varepsilon M}{\log M}
 \prod_{3\le p<M^{1/(3s)}}\left(1-\frac1{p-1}\right)
 \gg_\varepsilon M/\log^2 M .
\]
Every prime modulus violating the zero-free condition contributes
a zero of a primitive $L$-function. With $T_0=(\log M)^2$ the
number of these moduli is thus bounded by
\[
 \sum_{r\le M}\sum_{\nu\bmod r}^{*}N(9/10,T_0,\nu)
 \ll(M^2T_0)^{1/4}\log^{14}(MT_0)=o(M/\log^2 M).
\]
Here the star restricts the sum to primitive characters and $N$
counts zeros with real part at least $9/10$ and imaginary part of
modulus at most $T_0$. We used \cite[(1.2) and the discussion thereafter]{Kou}
with density exponent $5/2$. We may take
$c=1/(4s)$ independently of $\varepsilon$. To obtain $m\sim M$,
take $\varepsilon=1/j$ for $j\ge3$ and choose increasing thresholds
$M_j\to\infty$ above which the construction works for that $j$.
Use $\varepsilon=1/j$ for $M_j\le M<M_{j+1}$. Since $g$ is fixed
and odd, $(g,m-1)=1$ eventually.

\smallskip\noindent\textit{The large primes.}
Write $Z=(\log m)^{200}$. We claim that, uniformly over nonprincipal
characters $\nu$ modulo $m$,
\begin{equation}\label{eq:tailnu}
 \sum_{Z<p\le y}\frac{\nu(p)}p=o(1).
\end{equation}
For $b=Z,y$ Mellin inversion gives
\[
 \sum_p\sum_{j\ge1}\frac{\nu(p)^j}{jp^j}\exp(-p^j/b)
 =\frac1{2\pi i}\int_{(1/\log b)}
      \log L(1+s,\nu)\Gamma(s)b^s\,ds.
\]
Here and below $p$ runs over primes. Truncate at height
$T=(\log m)^{3/2}$ and move the line to $\Re s=-1/40$.
The Euler branch extends to this rectangle with
$|\log L(1+s,\nu)|\ll\log m$. Indeed apply Borel--Carath\'eodory
on discs centered at $2+it$, $|t|\le T$, of outer radius $1.08$
and inner radius $1.05$. The center value is bounded by absolute
convergence and periodicity gives a polynomial bound for $L$ on the
outer disc. These discs are zero-free by the choice of $m$ and the Euler product.
The residue is $\log L(1,\nu)$. By Stirling's formula the error is
\[
 O\left(b^{-1/40}\log m+
   \e^{-T}(1+\log m+\log_2 y)\right)=o(1),
\]
using $\log\zeta(1+1/\log b)\ll1+\log_2 b$ on the original tails
and $\log_2 y\asymp m^2$. Higher powers have the same contribution
up to $o(1)$ in both sums by absolute convergence. For the prime
terms the exponential weight can be replaced by $1_{p\le b}$ at
cost $O(1/\log b)$ by Chebyshev's bound and dyadic summation.
Subtraction proves \eqref{eq:tailnu}.

\smallskip\noindent\textit{The two smaller ranges.}
Set
\[
 w_0=\frac{\log m}{(\log_2 m)^4},\qquad K=\lceil(\log_2 m)^2\rceil.
\]
On the odd characters modulo $m$ use the uniform measure multiplied by
\[
 W(\xi)=\prod_{p\le w_0}\frac{|1+\xi(p)+\cdots+\xi(p)^K|^2}{K+1}.
\]
This is a probability measure. On expansion both integer arguments
of each character quotient are at most
$\exp(K\sum_{p\le w_0}\log p)=m^{o(1)}<m/2$. Orthogonality over odd
characters therefore detects only equality, and the diagonal has
weight one. The same argument after multiplying by $\xi(p)$ gives
\[
 \E_W\sum_{p\le w_0}\frac{1-\Re\xi(p)}p
 =\frac1{K+1}\sum_{p\le w_0}\frac1p=o(1).
\]
The measure of the odd characters of order less than $m-1$ is $o(1)$.
Indeed an odd exponent of a generator of the character group can
fail to be coprime to $m-1$ only by an odd prime divisor $>M^c$.
There are $O_c(1)$ such prime divisors and $\sup W\le(K+1)^{\pi(w_0)}
=m^{o(1)}$.
The excluded weighted mass is therefore $O_c(M^{-c}m^{o(1)})$.

For each fixed $j\ne0$ a second orthogonality calculation gives
\[
 \E_W\left|\sum_{w_0<p\le Z}\frac{\xi(p)^{gj}}p\right|^2
 =\sum_{w_0<p\le Z}\frac1{p^2}=o(1).
\]
All integer arguments are at most $m^{o(1)}Z^{g|j|}<m/2$, and the
new primes do not occur in $W$. The harmonic prime mass of this
range is bounded. Absolute summability of $\widehat P(j)$ now gives
\[
 \E_W\left|\sum_{w_0<p\le Z}
 \frac{P(\xi(p)^g)-(1-\delta_g)}{p}\right|=o(1)
\]
by first keeping finitely many frequencies. The omitted part
is bounded by $O(\sum_{|j|>J_0}|\widehat P(j)|)$ for each fixed $J_0$.
The sum of the two nonnegative errors has expectation $o(1)$ and
the full-order characters have mass $1-o(1)$. Restrict to them and
choose one $\xi$ for which both errors are $o(1)$.

\smallskip\noindent\textit{Evaluation.}
Choose $\zeta_p$ maximizing $\Re(\zeta_p\overline{\xi(p)})$, and put
$\zeta_m=1$. For every fixed prime $p$ we have $\xi(p)\to1$ and
$\zeta_p=1$ eventually, in particular for all $p\mid g$.
On the first range the cost is $o(1)$ by comparison with $\zeta_p=1$.
Since $\xi^g$ has order $m-1$, \eqref{eq:tailnu} applies uniformly
to $(\xi^g)^j$ whenever $(m-1)\nmid j$. Thus
\begin{align*}
 \sum_{p\le y}\frac{1-\Re(\zeta_p\overline{\xi(p)})}p
 &=\delta_g(\log_2 y-\log_2 w_0)\\
 &\quad+(1-\delta_g-a_{m-1})(\log_2 y-\log_2 Z)+o(1)\\
 &=\delta_g(\log_2 y-\log_2 w_0)+\tfrac14+o(1).
\end{align*}
Here $p=m$ is omitted when evaluating $P(\xi(p)^g)$ on the unit
circle and contributes $1/m$ to the original loss. For the last equality,
\eqref{eq:ah} and $\log_2 Z=o(\log_3 Q)$ give
\[
 (1-\delta_g-a_{m-1})(\log_2 y-\log_2 Z)
 =\frac{\pi\sin(\pi/g)\log_3 Q}{3g(m-1)^2}+o(1)
 =\frac14+o(1).
\]
The higher prime powers contribute $o(1)$ to the logarithm of the
ratio to the Mertens product, by dominated convergence since
$\zeta_p\overline{\xi(p)}\to1$ for each fixed $p$. As
$\log w_0\sim\log_2 m\sim\log_5 Q$, Mertens' theorem yields
\begin{align*}
 \prod_{p\le y}\left|1-\frac{\zeta_p\overline{\xi(p)}}p\right|^{-1}
 &=(1+o(1))\e^{\gamma-1/4}\log y
       \left(\frac{\log w_0}{\log y}\right)^{\delta_g}\\
 &=(\e^{\gamma-1/4}+o(1))(\log_2 Q)^{1-\delta_g}(\log_5 Q)^{\delta_g}.
 \qedhere
\end{align*}
\end{proof}

For this pair $m,\xi$ the product in \eqref{eq:finite} dominates
the one in \eqref{eq:lowerprod}. Since $m$ is prime,
\[
 \frac{\sqrt m}{\varphi(m)}
 \sim\frac{1}{\sqrt m}
 \sim\left(\frac{3g}{4\pi\sin(\pi/g)\log_3 Q}\right)^{1/4}.
\]
We therefore obtain
\begin{equation}\label{eq:Plower}
 \mathcal P_g(Q)\ge
 \bigl(c_g-o(1)\bigr)
 \frac{(\log_2 Q)^{1-\delta_g}(\log_5 Q)^{\delta_g}}
      {(\log_3 Q)^{1/4}} .
\end{equation}

\section{Realizing the local values in a dyadic interval}\label{sec:realize}
In this section $X$ denotes the lower endpoint of the conductor
interval. Put $d=\varphi(g)$, $a=(\log y)^{-2}$ and $z=\exp((\log y)^3)$.

We require many simultaneous prescriptions in a dyadic interval,
together with cancellation at larger primes. Compare the construction
for nonzero prescribed values at $p\nmid g$ in Lamzouri and
Mangerel \cite[Lemma~4.7]{LM}.
Here the reciprocal prime sum will be controlled inside each allowed
residue class. We treat $p\mid g$ separately in Section~\ref{sec:attain}.

\begin{proposition}\label{prop:crt}
Suppose $y\to\infty$ and $y\le(\log X)/(4d)$. Prescribe arbitrary
$\zeta_p\in\mu_g$ for $p\le y$, with $\zeta_p=1$ for $p\mid g$.
Let $v$ be a positive integer satisfying
\[
 y<p\le X^{1/(2d)}\ \text{for every prime }p\mid v,
 \qquad \sum_{p\mid v}\frac1p\le y^{-1/2}.
\]
The choice $v=1$ is allowed. For any coefficients $|b_p|\le1$
fixed before choosing the characters, there are
$\gg_g Xg^{-\pi(y)}/\log y$ distinct primitive characters of exact
order $g$ and squarefree conductor $X<q\le2X$ with $(q,v)=1$,
of local order $g$ at every prime dividing $q$, satisfying
\[
 \chi(p)=\zeta_p\quad(p\le y),\qquad
 \left|\sum_{y<p\le z}\frac{\chi(p)b_p}{p^{1+a}}\right|
 \le y^{-1/4}.
\]
\end{proposition}
\begin{proof}
Let $K=\mathbb Q(\mu_g)$ with integer ring $\om$ and norm $N$.
Use Lemma~\ref{lem:recip} with the order parameter there equal
to $g$. Write $\chi_\alpha=\chi_{\alpha,g}$ for
$0\ne\alpha\equiv1\bmod g^3\om$. In this section $d=\varphi(g)$
is the dimension of the coordinate box.

Fix an integral basis and let $\mathcal B$ be a small open box in real
basis coordinates whose closure lies in $1<N(x)<2$, with every
archimedean absolute value bounded away from zero. Such a box exists
around a positive real scalar times the element $1$. For
$\alpha\in X^{1/d}\mathcal B\cap\om$ we have $X<N\alpha<2X$.
The congruences select classes modulo
\[
 D=g^3\prod_{\substack{p\le y\\p\nmid g}}p\le X^{1/(4d)+o(1)}.
\]
Each class has $\asymp_g X/D^d$ representatives. By the Chinese
remainder theorem the fraction of classes allowed is
\[
 g^{-3d}\prod_{\substack{p\le y\\p\nmid g}}
 \left(\frac1g\prod_{\mathfrak p\mid p}
              (1-1/N\mathfrak p)\right)
 \asymp_g \frac{g^{-\pi(y)}}{\log y}.
\]
For the last estimate, degree-one primes over $p\nmid g$ occur exactly
when $p\equiv1\bmod g$, in which case there are $d$ of them.
Mertens' theorem in this fixed progression gives
$\sum_{p\le y,\,p\equiv1\bmod g}d/p=\log_2 y+O_g(1)$.
The higher degrees contribute an absolutely convergent product.
The initial number of points is consequently
$\asymp_g Xg^{-\pi(y)}/\log y=X^{1-o(1)}$.

Within each allowed class the basis coordinates after division by the
step $D$ range independently over intervals of length at least
$X^{1/(2d)}$ for large $X$. For $(b,D)=1$ and $b\le X^{1/(2d)}$, the
distribution modulo $b\om$ differs from uniform by $O_g(bX^{-1/(2d)})$
in total variation, by counting in each coordinate.
Since $y\ll\log X$, we have $z^2=X^{o(1)}<X^{1/(2d)}$ for large $X$.
For distinct primes $y<p,r\le z$, take $b=pr$. The Chinese remainder
theorem and Lemma~\ref{lem:recip} give
$\mathbb E[\chi_\alpha(p)\overline{\chi_\alpha(r)}]\ll_g prX^{-1/(2d)}$,
where the expectation is within any one allowed class. The diagonal
terms are at most one. It follows that the mean square
of the prime sum in the proposition is
\[
 \ll_g \sum_{p>y}p^{-2}+z^2X^{-1/(2d)}\ll_g 1/y.
\]
The fraction violating the required inequality is $O_g(y^{-1/2})$,
uniformly in the coefficients, which may depend on $X,y,v$.

We can also require $(N\alpha,v)=1$. For each prime $r\mid v$,
every residue class modulo $r\om$ has probability
$O_g(r^{-d})$ within each allowed class modulo $D$, since
$r\le X^{1/(2d)}$ and $(D,r)=1$. The condition $r\mid N\alpha$
means that $\alpha$ lies in one of at most $d$ prime ideals above
$r$, each of index at least $r$. At most $d r^{d-1}$ residue
classes are therefore excluded. The total loss in proportion is
$O_g(\sum_{p\mid v}1/p)=O_g(y^{-1/2})$.

We next ensure that $N\alpha$ is squarefree. The conditions already
exclude all prime divisors up to $y$. For $y<r\le X^{1/(5d)}$ prime,
we have $r^2\le X^{2/(5d)}\le X^{1/(2d)}$ and $r\nmid D$.
In each coordinate a fixed residue modulo $r^2$ has probability
at most $r^{-2}+O(X^{-1/(2d)})\ll r^{-2}$. Multiplying over the $d$
coordinates shows that a class modulo $r^2\om$ has probability
$O_g(r^{-2d})$ within any allowed class. The proportion for which $r^2\mid N\alpha$
is $O_g(r^{-2})$. Indeed either a prime ideal of degree at least two
divides $(\alpha)$, or a degree-one prime ideal occurs twice, or two
distinct degree-one prime ideals occur. Each condition has index at
least $r^2$ and is detected modulo $r^2\om$. The total loss here is
$O_g(1/y)$ in proportion.

For larger $r$, there are $O(X^{1-1/(5d)})$ integers up to $2X$
divisible by some such $r^2$. Each integer $n$ is the norm of at most
$\tau_d(n)$ integral ideals, by comparing the local factors with those
of $\zeta(s)^d$. Each principal ideal has $O_g(1)$ generators in the
box, since their ratios are units with all conjugates bounded by
constants depending only on the box. Thus the final loss is
$O_g(X^{1-1/(5d)+o(1)})$, negligible compared with the initial count.

For the remaining elements, each $r\mid N\alpha$ occurs once, through
a single degree-one prime ideal. Since $r\nmid g$, it follows that
$r\equiv1\bmod g$ and $r$ splits completely. Its local character on
$\mathbb F_r^\times$ has order $g$. Hence $\chi_\alpha$ is primitive
of conductor $N\alpha$ and exact order $g$. Different prime ideals
above a split $r$ give distinct local characters, since Galois
conjugation acts faithfully on $\mu_g$ and the local symbol is onto.
The character therefore determines $(\alpha)$, so the bounded
multiplicity of generators proves the claimed count.
\end{proof}
\section{Attaining the optimized product}\label{sec:attain}
We realize the maximum with an independent parameter $x$.
Uniformly as $x\to\infty$ with $x\le Q$, we will construct at least
\begin{equation}\label{eq:many}
 N_g(Q)\exp\left(-C_g'\frac{\log x}{(\log_2 x)^3}\right)
\end{equation}
characters of squarefree conductor in $\mathcal F_g(Q)$ such that
$M(\chi)/\sqrt q\ge(1-o(1))\mathcal P_g(x)$.
Choose $m,\xi$ attaining $\mathcal P_g(x)$. For each $p\le\log x$
with $p\nmid m$ choose a root $\zeta_p$ attaining the maximum
defining $U_p(\xi(p))$. At $p\mid m$ choose any root. Put
\[
 y=\frac{\log x}{(\log_2 x)^2},\qquad
 a=(\log y)^{-2},\qquad z=\exp((\log y)^3).
\]
The factors omitted on $(y,\log x]$ have product $1+o(1)$ by
Mertens' theorem, uniformly in the chosen pair.

\smallskip\noindent\textit{The primes of smaller local order.}
Take $\mathcal D$ to consist of the proper divisors of $g$ greater
than one. We first choose a character $\psi$ of squarefree conductor
$v\le Q^{1/4}$ counted by $a_{\mathcal D}(v)$, supported on primes
$y<p\le Q^{1/(100g)}$ and satisfying \eqref{eq:avoid} with $u=y$.
Section~\ref{sec:bulk} gives
\[
 \sum_{v}\frac{a_{\mathcal D}(v)}v
 \gg_g\left(\frac{\log Q}{\log y}\right)^{\tau(g)-2},
\]
where $v$ is subject to these restrictions. When $g$ is prime
we simply take $v=1$. For composite $g$ these additional choices
supply the power of $\log Q$ in \eqref{eq:familysize}. Fix one
such $\psi$ for the next steps.

\smallskip\noindent\textit{The primes dividing the order.}
There is a prime $\ell$ between $\sqrt y$ and $y$ and an order-$g$
character $\lambda\bmod\ell$ with
$\lambda(p)=\zeta_p\overline{\psi(p)}$ for $p\mid g$.
Indeed these rational primes generate a subgroup isomorphic to
$(\Z/g\Z)^{\omega(g)}$ in $K^\times/K^{\times g}$, where
$K=\mathbb Q(\mu_g)$ and $\omega(g)$ counts the distinct prime factors of $g$.
If their product with integer exponents is a $g$th power in $K$,
its positive real $g$th root belongs to $K$. This root generates
a real Galois subfield since $K/\mathbb Q$ is abelian. All its
conjugates are real and solve the same equation, which has just one
real root for odd $g$. Hence the root is rational and all exponents
are divisible by $g$. Kummer theory in $K(p^{1/g}:p\mid g)/K$
therefore permits arbitrary Frobenius multipliers on these roots.
By Chebotarev's theorem \cite[Algebraic Number Theory, Theorem~8.31]{Milne},
there are $\asymp_g y/\log y$ prime ideals of norm at most $y$
with this Frobenius. Those of higher degree or norm at most
$\sqrt y$ number $O_g(\sqrt y)$, and there are only finitely many
patterns. We may thus choose a degree-one prime in the stated interval.
Write $\mathfrak l$ for the chosen ideal and $\mathfrak L$ for a
prime above it in the Kummer extension. We use arithmetic Frobenius.
As $N\mathfrak l=\ell$ and $\ell\equiv1\bmod g$, for each $p\mid g$
we have
\[
 \frac{\operatorname{Frob}_{\mathfrak l}(p^{1/g})}{p^{1/g}}
 \equiv p^{(\ell-1)/g}\pmod{\mathfrak L}.
\]
Reduction is injective on $\mu_g$, so the order-$g$ power residue
character $\lambda$ at $\mathfrak l$ has precisely the prescribed
values. For the Kummer correspondence see \cite[Fields and Galois Theory, Theorem~5.30]{Milne}.

Fix one such pair $\ell,\lambda$ for each $\psi$. Apply
Proposition~\ref{prop:crt} with $X=Q/(v\ell)$ and this $v$.
We have $X\ge Q^{3/4}/y\ge Q^{2/3}$, so $y=o(\log X)$ and
$Q^{1/(100g)}\le X^{1/(2\varphi(g))}$. Prescribe
$\zeta_p\overline{\psi(p)\lambda(p)}$ at $p\le y$, $p\nmid g\ell$,
one at $p\mid g$, and any root at $\ell$. Take
$b_p=\psi(p)\lambda(p)\overline{\xi(p)}$ in the prime sum.
For each resulting base character $\chi_\ast$ put
$\chi=\chi_\ast\psi\lambda$.

The three conductors are pairwise coprime. Indeed the base
conductor is prime to $v$ and has no prime factor up to $y$,
while $\ell\le y$ and all factors of $v$ exceed $y$.
Hence $\chi$ is primitive of exact order $g$ and squarefree
conductor in $(Q,2Q]$. The local factors of order strictly less
than $g$ recover $v$ and $\psi$ uniquely. They determine our choice
of $\ell,\lambda$, so the base character is recovered as well.
We have therefore obtained at least a constant times
\[
 \frac{Q}{y g^{\pi(y)}\log y}\sum_v\frac{a_{\mathcal D}(v)}v
 \gg_g\frac{N_g(Q)}{y g^{\pi(y)}(\log y)^{\tau(g)-1}}
\]
distinct characters. Here $\pi(y)$ counts the primes up to $y$.
Since $\log(y g^{\pi(y)}(\log y)^{\tau(g)-1})
\ll_g\log x/(\log_2 x)^3$, this proves \eqref{eq:many}.

We obtain $\chi(p)=\zeta_p$ for $p\le y$ apart from the single prime
$\ell$, whose omission changes the product by a relative $O(1/\ell)$.
Consequently
\begin{equation}\label{eq:eval}
 |L(1+a,\chi\overline\xi)|=(1+o(1))
 \prod_{p\le\log x}\left|1-\frac{\zeta_p\overline{\xi(p)}}p\right|^{-1}.
\end{equation}
The change from damping primes up to $y$ in the logarithm is
$O(a\sum_{p\le y}(\log p)/p)=o(1)$. The prime sum from $y$ to $z$
is $O(y^{-1/4})$, and $\sum_{n>z}n^{-1-a}\ll z^{-a}/a=o(1)$.
Higher powers above $y$ contribute $O(1/y)$.

\smallskip\noindent\textit{Both branches at two.}
Let $S(t)=\sum_{n\le qt}\chi(n)$ on $[0,1)$ and extend periodically.
Its $n$th Fourier coefficient for $n\ne0$ is
$\tau(\chi)\overline{\chi(-n)}/(2\pi i n)$ by integration.
Its Fej\'er mean with multipliers $(1-|n|/N)_+$ has modulus at most
$M(\chi)$. Sum this mean at $b/m+s/2$ against $\overline{\xi(b)}$
over all residues, where $s=0,1$. The constant term vanishes.
Using $\sum_b\overline{\xi(b)}e(nb/m)=\tau(\overline\xi)\xi(n)$
and the opposite parities, we pair the positive and negative
frequencies and then conjugate the inner sum to obtain
\[
 \frac{\sqrt{qm}}\pi\left|\sum_{n\le N}\left(1-\frac nN\right)
 \frac{(-1)^{sn}\chi(n)\overline{\xi(n)}}n\right|
 \le\varphi(m)M(\chi).
\]
Write $f=\chi\overline\xi$.
Removing the linear weight at $N=\lfloor u\rfloor$ costs at most one,
since $\sum_{n\le N}|f(n)|/N\le1$. The identity
\[
 \sum_{n\ge1}\frac{(-1)^{sn}f(n)}{n^{1+a}}
 =a\int_1^\infty\left(\sum_{n\le u}\frac{(-1)^{sn}f(n)}n\right)
 \frac{du}{u^{1+a}}
\]
preserves this additive error because the measure has mass one.
For $s=0$ the series is $L(1+a,f)$. For $s=1$ subtract the full
series from twice its even part to obtain
$(2^{-a}f(2)-1)L(1+a,f)$.
Taking the larger of the two bounds gives
\[
 \frac{M(\chi)}{\sqrt q}
 \ge\frac{\sqrt m}{\pi\varphi(m)}
 \left(\max\{1,|1-2^{-a}f(2)|\}\,|L(1+a,f)|-1\right).
\]
If $2\nmid m$ then $f(2)=\zeta_2\overline{\xi(2)}$ since
$\ell>\sqrt y>2$. If $2\mid m$ then $f(2)=0$. Replacing $2^{-a}$
by $1$ in the maximum changes it by at most $O(a)$, hence by
a relative $o(1)$. Now \eqref{eq:eval} gives
\[
 \frac{M(\chi)}{\sqrt q}\ge(1-o(1))\mathcal P_g(x)-\frac{\sqrt m}{\pi\varphi(m)}
                  \ge(1-o(1))\mathcal P_g(x),
\]
since $\sqrt m/\varphi(m)\ll1$ and \eqref{eq:Plower} with $Q$
replaced by $x$ gives $\mathcal P_g(x)\to\infty$.
This completes the construction for \eqref{eq:many}.

\begin{proof}[Proof of Theorem~\ref{thm:finite}]
Take $x=Q$. By \eqref{eq:Plower} the additive error in \eqref{eq:bulkupper} is
$o(\mathcal P_g(Q))$. Applying \eqref{eq:bulkupper} outside the
exceptional set of Proposition~\ref{prop:bulk} gives \eqref{eq:countup}.
By \eqref{eq:familysize} and \eqref{eq:many} we have
\eqref{eq:countdown} with $K_g$ sufficiently large. Both estimates are uniform, so we can take
the same $\varepsilon_Q\to0$ in them.

For every integer $j$ in \eqref{eq:ranks}, fewer than $j$ values
exceed the upper threshold and at least $j$ values reach the lower
threshold. Hence
\[
 (1-\varepsilon_Q)\mathcal P_g(Q)\le V_j(Q)
       \le(1+\varepsilon_Q)\mathcal P_g(Q).
\]
The rank $J$ lies in this interval since
\[
 \frac{K_g}{(\log_2 Q)^3}
   <\frac{1}{\log_2 Q}
   <\frac{\eta_g\log_3 Q}{\log_2 Q}
\]
for large $Q$, and both gaps multiplied by $\log Q$ tend to infinity.
Thus taking the integer part in the definition of $J$ has no effect
on the conclusion. Because the lower bound counts only squarefree
conductors, the same conclusion holds for that subfamily.
\end{proof}

\begin{proof}[Proof of Theorem~\ref{thm:main}]
Substitution of \eqref{eq:Plower} into \eqref{eq:finite} proves
\eqref{eq:lower}. Under GRH, substitution of \eqref{eq:Pupper}
proves \eqref{eq:upper}. For the largest value use
\eqref{eq:allupper} and \eqref{eq:Plower} to obtain
\[
 V_1(Q)\le (2^{1-\delta_g}+o(1))\mathcal P_g(Q)
          =(2^{1-\delta_g}+o(1))V_J(Q).
\]
This gives \eqref{eq:ratio}. Combining \eqref{eq:upper} and
\eqref{eq:ratio} yields \eqref{eq:top}, since
$2^{1-\delta_g}\cdot 2^{\delta_g}c_g=2c_g$.
\end{proof}

\clearpage
\section{The rank and the upper tail}\label{sec:distribution}
We work unconditionally. In this section one may count either all
characters in $\mathcal F_g(Q)$ or only those of squarefree conductor.
Use $N_g(Q)$ and $V_j(Q)$ for the size and order statistics in the
chosen family. The two sizes are comparable by \eqref{eq:familysize}.

\subsection*{Changing the argument of the finite maximum}
Suppose $x\le X$ tend to infinity and $\log_2 x/\log_2 X\to s$
with $0<s\le1$. We claim that
\begin{equation}\label{eq:scaling}
 \frac{\mathcal P_g(x)}{\mathcal P_g(X)}
   =(1+o(1))\left(\frac{\log_2 x}{\log_2 X}\right)^{1-\delta_g}.
\end{equation}
To compare the maximizing pairs, first consider $\mathcal P_g(X)$.
For $m>(\log_2 X)^2$, we have
\[
 \frac{\sqrt m}{\pi\varphi(m)}\mathcal E_\xi(\log X)
 \ll\frac{\log(3m)}{\sqrt m}\log_2 X\ll\log_3 X
\]
by Mertens' theorem and $m\le(\log_2 X)^7$. This is negligible
by \eqref{eq:Plower}. Furthermore, \eqref{eq:coarse} with $y=\log X$
and \eqref{eq:Plower} show that $h=\ord(\xi^g)$ tends to infinity
for any maximizing pair. The same facts hold with $x$ in place of $X$.

Consequently each of the two maximizing pairs is admissible in
both maxima, since $(\log_2 X)^2\le(\log_2 x)^7$ eventually.
Apply \eqref{eq:prod} with $y=u=\log x$ and $v=\log X$ to each pair.
By \eqref{eq:ah} we have $a_h=1-\delta_g+o(1)$. The ratio of its
contributions at $x$ and $X$ is therefore
\[
 (1+o(1))\left(\frac{\log_2 x}{\log_2 X}\right)^{a_h}
   =(1+o(1))\left(\frac{\log_2 x}{\log_2 X}\right)^{1-\delta_g}.
\]
The pair maximizing at $X$ gives the lower bound in
\eqref{eq:scaling}, and the pair maximizing at $x$ gives the upper
bound. This argument is uniform when the ratio of iterated logarithms
stays bounded away from zero.

\begin{proof}[Proof of Theorem~\ref{thm:ranks}]
Put $x=N_g(Q)/j$ and $R=\log x$. By hypothesis $R\to\infty$.
First suppose $R\le\log Q/(\log_2 Q)^2$.
Proposition~\ref{prop:shorter} excludes $o(N_g(Q)\e^{-R})=o(j)$
characters. This remains true on restriction to squarefree
conductors by \eqref{eq:familysize}. For every remaining character,
\eqref{eq:bulkupper} and \eqref{eq:Plower} give
\[
 \frac{M(\chi)}{\sqrt q}\le(1+o(1))\mathcal P_g(x).
\]
Conversely, the number of squarefree examples from \eqref{eq:many},
divided by $j$, is at least
\[
 \exp\left(R-C_g'\frac{R}{(\log R)^3}\right)\longrightarrow\infty .
\]
All these examples reach $(1-o(1))\mathcal P_g(x)$.
The two counts give \eqref{eq:moving}. We need the exceptional set
estimate separately at each rank, with a uniform bound for its size.
No union over the ranks is taken.

Now suppose $R>\log Q/(\log_2 Q)^2$. By \eqref{eq:familysize},
\[
 j\le N_g(Q)\exp\left(-\frac{\log Q}{(\log_2 Q)^2}\right)
    \le Q\exp\left(-K_g\frac{\log Q}{(\log_2 Q)^3}\right)
\]
for all sufficiently large $Q$. Taking $\eta_g$ as in
Theorem~\ref{thm:finite}, we have $j$ in \eqref{eq:ranks}. Moreover
\[
 \frac{\log Q}{(\log_2 Q)^2}< R
 \le \eta_g\frac{\log Q\log_3 Q}{\log_2 Q}+O_g(\log_2 Q).
\]
Thus $x\le Q$ and $\log_2 x=\log R\sim\log_2 Q$.
Theorem~\ref{thm:finite} gives $V_j(Q)\sim\mathcal P_g(Q)$,
and \eqref{eq:scaling} proves \eqref{eq:moving} in this range too.

For $j=\lfloor Q\exp(-(\log Q)^s)\rfloor$ with fixed $0<s<1$,
\eqref{eq:familysize} gives
\[
 R=(\log Q)^s+O_g(\log_2 Q),\qquad
 \frac{\log R}{\log_2 Q}=s+o(1).
\]
This rank is in the first range. Equations \eqref{eq:moving},
\eqref{eq:scaling} and \eqref{eq:finite} give \eqref{eq:power}.
The estimates are uniform for $s$ in compact subintervals of $(0,1)$.

For $0<t<1$ take $s_\pm=t^{1/(1-\delta_g)}\pm\varepsilon$ with
$0<s_-<s_+<1$ and put $j_\pm=\lfloor Q\exp(-(\log Q)^{s_\pm})\rfloor$.
By \eqref{eq:power}, eventually
\[
 V_{j_-}(Q)<tV_J(Q)<V_{j_+}(Q).
\]
The count in \eqref{eq:distribution} is thus at least $j_+$ and
strictly less than $j_-$. This holds for either a strict or a
nonstrict threshold, even in the presence of ties. Taking the
iterated logarithm of $Q$ divided by the count, dividing by
$\log_2 Q$ and then letting $\varepsilon\downarrow0$ proves
\eqref{eq:distribution}. For $t$ in a compact subinterval of
$(0,1)$ the same $\varepsilon$ works throughout.
\end{proof}

\subsection*{Other reference ranks}
The same inversion gives a relative distribution at every rank $j$
in Theorem~\ref{thm:ranks}. With $R=\log(N_g(Q)/j)$, for fixed
$0<t<1$ the proportion of characters satisfying
$M(\chi)/\sqrt q>tV_j(Q)$ is
\[
 \exp\!\left\{-R^{\,t^{1/(1-\delta_g)}+o(1)}\right\}.
\]
Indeed, for fixed $0<s<1$, the rank
$k=\lfloor N_g(Q)\exp(-R^s)\rfloor$ satisfies $j<k=o(N_g(Q))$,
and $\log_2(N_g(Q)/k)\sim s\log R$. Equations \eqref{eq:moving}
and \eqref{eq:scaling} imply $V_k(Q)/V_j(Q)\to s^{1-\delta_g}$.
The preceding argument with $s_\pm$ proves the assertion.

\subsection*{An additive estimate for all ranks beyond $J$}
On the scale of $V_J(Q)$ we have the uniform estimate
\[
 \max_{J\le j\le N_g(Q)}
 \left|\frac{V_j(Q)}{V_J(Q)}
 -\left(\frac{\log(1+\log(N_g(Q)/j))}{\log_2 Q}\right)^{1-\delta_g}
 \right|=o(1).
\]
To prove this, take ranks realizing the maximum on any sequence
$Q\to\infty$. Pass to a subsequence on which the fraction inside
the power converges. Its limit lies in $[0,1]$ by \eqref{eq:familysize}
and $j\ge J$. For a positive limit, $\log(N_g(Q)/j)\to\infty$,
so \eqref{eq:moving}, \eqref{eq:scaling} and \eqref{eq:finite} show
that the difference tends to zero. For limit zero the rank
eventually exceeds $\lfloor Q\exp(-(\log Q)^s)\rfloor$ for
every fixed $s>0$ less than one. Monotonicity and \eqref{eq:power}
then give a limsup at most $s^{1-\delta_g}$ for the normalized value.
Letting $s\downarrow0$ completes the proof.

\clearpage
\section{When can the GRH constant be attained?}\label{sec:criterion}
Assume GRH throughout this section. We say that an upper bound
is attained along a sequence when the ratio to its main term tends
to one. Let $\xi$ range over odd primitive characters of conductor
$m$ and, as in Section~\ref{sec:opt}, put
\[
 h=\ord(\xi^g),\qquad w=(\log(3m))^2(1+\log_2(3m))^7 .
\]

\begin{proposition}\label{prop:criterion}
We have
\begin{equation}\label{eq:limsup}
\begin{aligned}
 &\limsup_{Q\to\infty}
 \frac{V_J(Q)(\log_3 Q)^{1/4}}{(\log_2 Q)^{1-\delta_g}(\log_5 Q)^{\delta_g}}\\
 &\qquad=2^{\delta_g}c_g
     \limsup_{\substack{m\to\infty\\ \xi\bmod m\ {\rm primitive,\ odd}}}
      \sqrt{\frac{\ord(\xi^g)}m}
       \prod_{\substack{p\le w\\p\nmid m}}
       \left(1-\frac1p\right)U_p(\xi(p)).
\end{aligned}
\end{equation}
The bound \eqref{eq:upper} is attained along a sequence if and only
if there are odd primitive characters $\xi\bmod m$, with $m\to\infty$,
for which
\[
 \frac{\ord(\xi^g)}m\longrightarrow1,\qquad
 |L(1,\xi^g)|\sim2\e^\gamma\log_2 m .
\]
Along any such sequence, eventually $m=p^a$ with $p$ an odd prime
tending to infinity and $\ord(\xi^g)=\varphi(m)$.
For every such sequence of auxiliary characters we have
\[
 |L(1,\xi^{gj})|\sim2\e^\gamma\log_2 m
 \qquad\text{for every fixed integer }j\ne0.
\]
Attainment of \eqref{eq:top} additionally requires
$V_1(Q)/V_J(Q)\to 2^{1-\delta_g}$.
\end{proposition}
\begin{proof}
In the range $m\asymp h\asymp\sqrt{\log_3 Q}$, retain the local
ratios through $w$ in the derivation of \eqref{eq:optimization}.
Using \eqref{eq:ah} gives
\begin{equation}\label{eq:normalized}
\begin{aligned}
 &\frac{\sqrt m\,\mathcal E_\xi(\log Q)}{\pi\varphi(m)}
   \frac{(\log_3 Q)^{1/4}}{(\log_2 Q)^{1-\delta_g}(\log_5 Q)^{\delta_g}}\\
 &\quad=(1+o(1))\sqrt{\frac hm}
  \prod_{\substack{p\le w\\p\nmid m}}
           \left(1-\frac1p\right)U_p(\xi(p))\\
 &\qquad\quad{}\times\frac{2^{\delta_g}\e^\gamma}{\pi}
    \frac{(\log_3 Q)^{1/4}}{\sqrt h}
    \exp\left(-\frac{\pi\sin(\pi/g)\log_3 Q}{3gh^2}\right).
\end{aligned}
\end{equation}
Indeed $(\log_3 Q)/h^4=o(1)$ and $(\log_2 w)/h^2=o(1)$.
By \eqref{eq:Plower} and the argument following \eqref{eq:optimization},
every maximizing pair is in this range. The last line of
\eqref{eq:normalized} is at most $2^{\delta_g}c_g$
by the maximization in Section~\ref{sec:opt}. Theorem~\ref{thm:finite}
now gives the upper inequality in \eqref{eq:limsup}.

The lower bound \eqref{eq:lower} makes the left-hand side positive.
Hence the limsup on the right is positive as well. Take a sequence
of pairs approaching this latter limsup. Each local factor in the
product is at most one, so $h\asymp m$. Choose $Q$ so that
\[
 \log_3 Q=\frac{3gh^2}{4\pi\sin(\pi/g)}.
\]
Then $m\le(\log_2 Q)^7$ and the last line of \eqref{eq:normalized}
is maximal. This proves the reverse inequality. It follows that
\eqref{eq:upper} is attained precisely when $h/m\to1$ and the local
product in \eqref{eq:limsup} tends to one along a single sequence.

For $|v|=1$ one has
\[
 -\log\big((1-1/p)U_p(v)\big)\asymp_g\frac{1-\Re(v^g)}p .
\]
For the ordinary branch the logarithmic cost is
$\frac12\log(1+2(1-P(v^g))/(p(1-1/p)^2))$.
Use $1-\cos(t/g)\asymp_g1-\cos t$ for $|t|\le\pi$.
The additional branch at two has normalized value at most $2/3$,
since $\max_{|z|=1}|1-z|/|2-z|=2/3$. Hence it preserves the comparison.
If $h/m\to1$, then $\varphi(m)/m\to1$. In fact $h\mid\varphi(m)$
and eventually $h>m/2$, so $h=\varphi(m)$. It follows that
$\ord(\xi)=\varphi(m)$ and $(g,\varphi(m))=1$. The character group
is cyclic, hence so is $(\Z/m\Z)^\times$. Since $\varphi(m)/m\to1$,
$m$ is eventually odd. The classification of cyclic unit groups then
gives $m=p^a$ with $p\to\infty$.

Also $\sum_{p\mid m}1/p\le-\log(\varphi(m)/m)=o(1)$.
Thus, under $h/m\to1$, we have
\[
 \prod_{\substack{p\le w\\p\nmid m}}(1-1/p)U_p(\xi(p))\to1
 \quad\Longleftrightarrow\quad
 \sum_{p\le w}\frac{1-\Re(\xi(p)^g)}p=o(1).
\]

For nonprincipal $\nu=\xi^g$ the GRH estimate \eqref{eq:tail}
and absolute convergence of the higher powers give
\[
 \log\frac{\e^\gamma\log w}{|L(1,\nu)|}
 =\sum_{p\le w}\sum_{l\ge1}
       \frac{1-\Re(\nu(p)^l)}{lp^l}+o(1).
\]
This follows by taking the Euler logarithm from the right at $1$.
The double sum is nonnegative and comparable to its $l=1$ part,
by $1-\Re(z^l)\le l^2(1-\Re z)$ for $|z|=1$ or $z=0$.
Since $\log w\sim2\log_2 m$, this proves the equivalence.
For a fixed nonzero $j$, use the same argument with the $|j|$th
power or its conjugate, which is nonprincipal eventually since
$h\to\infty$. The estimate of the linear term follows from
$1-\Re(z^{|j|})\le j^2(1-\Re z)$, so the sequence need not depend
on $j$. Finally, if the main term in \eqref{eq:top} is attained
along a sequence, \eqref{eq:ratio} and \eqref{eq:upper} force
both bounds to be attained along that sequence. This proves the
necessary condition for $V_1$.
\end{proof}

\subsection*{The optimizing conductor at the upper endpoint}
Suppose that \eqref{eq:upper} is attained along a sequence, and
choose any maximizing pair $(m,\xi)$ in \eqref{eq:finite} for
each $Q$ in the sequence. In \eqref{eq:normalized} the first
two factors after $1+o(1)$ are at most one. The remaining factor,
divided by its maximum over $h>0$, is
\[
 \left(\frac{4\pi\sin(\pi/g)\log_3 Q}{3gh^2}\right)^{1/4}
 \exp\left(\frac14-\frac{\pi\sin(\pi/g)\log_3 Q}{3gh^2}\right).
\]
Since $x^{1/4}\exp((1-x)/4)$ has its unique maximum at $x=1$
and tends to zero as $x\to0$ or $x\to\infty$, this expression can
approach one only if $4\pi\sin(\pi/g)\log_3 Q/(3gh^2)\to1$.
Consequently
\[
 \ord(\xi^g)\sim m\sim2\sqrt{\frac{\pi\sin(\pi/g)}{3g}\log_3 Q},
 \qquad |L(1,\xi^g)|\sim2\e^\gamma\log_2 m .
\]
These conclusions also hold if the upper bound \eqref{eq:top}
is attained. In that case one additionally needs
$V_1(Q)/V_J(Q)\to 2^{1-\delta_g}$.
Whether this ratio can be attained remains open.

\subsection*{A quantitative comparison}
For every odd primitive $\xi\bmod m$ we also have, uniformly as $m\to\infty$,
\[
 \sqrt{\frac hm}\prod_{\substack{p\le w\\p\nmid m}}
          (1-1/p)U_p(\xi(p))
 \le (1+o(1))
       \left(\frac{|L(1,\xi^g)|}{2\e^\gamma\log_2 m}\right)^{1/g^2}.
\]
Indeed, for $|v|=1$ put $t=\operatorname{Arg}(v^g)$. The inequality
$|\sin(t/2)|\le g|\sin(t/(2g))|$ gives
$1-P(v^g)\ge(1-\Re(v^g))/g^2$. Concavity of the logarithm applied
to the cost of the ordinary branch therefore yields
\[
 (1-1/p)U_p(v)\le
 \left(\frac{1-1/p}{|1-v^g/p|}\right)^{1/g^2}.
\]
This also covers the extra branch at two, since its normalized
value is at most $2/3<3^{-1/g^2}$. Finally,
$\sqrt{h/m}\le(\varphi(m)/m)^{1/g^2}$ supplies the factors at
$p\mid m$. Apply \eqref{eq:tail} and Mertens' theorem to the resulting
product through $w$.

\section{An unconditional bound for individual characters}\label{sec:uncond}
We now dispense with GRH. The main point is that a real
nonprincipal character can occur in the Fourier expansion of
$P(\xi(p)^g)$ only at frequencies of absolute value at least
$\ord(\xi^g)/2$.

\subsection*{The prime sum for non-real characters}
For any non-real character $\nu\bmod m$ and $Y\ge m\ge3$ we have
\begin{equation}\label{eq:nonreal}
 \left|\Re\sum_{m<p\le Y}\frac{\nu(p)}p\right|\ll1
\end{equation}
with an absolute constant. Let $\nu^*$ be the primitive character
of conductor $f\mid m$ inducing $\nu$. The two agree for $p>m$.
For $u\ge3$ write $\sigma_u=1+1/\log u$. The Euler product gives
\[
 \Re\sum_{p\le u}\frac{\nu^*(p)}p
     =\log|L(\sigma_u,\nu^*)|+O(1).
\]
Indeed the prime powers of exponent at least two contribute $O(1)$,
and Chebyshev's bound and partial summation give
\[
 \frac{1}{\log u}\sum_{p\le u}\frac{\log p}{p}
       +\sum_{p>u}p^{-\sigma_u}\ll1.
\]

To compare the two logarithms, write $\rho=b+i\gamma_\rho$ for
the nontrivial zeros of $L(s,\nu^*)$, counted with multiplicity.
By the Hadamard product for the completed $L$-function
\cite[Chapters~12 and~14]{Dav}, for $1<\sigma\le\sigma_m$ we have
\[
 \sum_\rho K_\rho(\sigma)
 =\frac12\log(f/\pi)+\Re\frac{L'}L(\sigma,\nu^*)+O(1),\qquad
 K_\rho(\sigma)=\frac{\sigma-b}{(\sigma-b)^2+\gamma_\rho^2}.
\]
At $\sigma_m$ the sum is $\ll\log m$ since
$|L'/L(\sigma_m,\nu^*)|\le-\zeta'/\zeta(\sigma_m)\ll\log m$.
For $|\gamma_\rho|\le1$ the classical zero-free region for
non-real characters gives $1-b\gg1/\log(3m)$. Hence
\[
 \frac{K_\rho(\sigma)}{K_\rho(\sigma_m)}
 \le\frac{\sigma_m-b}{\sigma-b}\ll1.
\]
For $|\gamma_\rho|>1$ the ratio is at most $5$ by direct comparison
of the denominators. Positivity now gives
$|\Re(L'/L)(\sigma,\nu^*)|\ll\log m$ throughout the interval.
Integration from $\sigma_Y$ to $\sigma_m$ costs $O(1)$, proving
\eqref{eq:nonreal}.

For a real nonprincipal character $\nu\bmod m$ we use only
\[
 \left|\sum_{m<p\le Y}\frac{\nu(p)}p\right|\ll\log m.
\]
Mertens' theorem suffices up to $\min(Y,\e^m)$. Beyond $\e^m$,
we have $m\le\log t$ for $t\ge\e^m$, so the Siegel--Walfisz
theorem and partial summation bound the remaining sum by $O(1)$.

\subsection*{The contribution of real powers}
Put $T=\log_2 Y$. Uniformly for odd primitive $\xi\bmod m$ with
$3\le m\le(\log Y)^7$, we claim that
\begin{equation}\label{eq:productuncond}
 \frac{\sqrt m}{\pi\varphi(m)}\mathcal E_\xi(Y)
 \ll_g (\log Y)^{1-\delta_g}\frac{(\log T)^{\delta_g}}{T^{1/4}} .
\end{equation}
For $m>T^2$ this follows from \eqref{eq:coarse}, since
\[
 \frac{(T+m^{1/16})^{\delta_g}}{\sqrt m}
 \ll_g T^{\delta_g-1}+T^{-1+\delta_g/8}\ll_g T^{-1/4}.
\]
Suppose henceforth that $m\le T^2$ and set $h=\ord(\xi^g)$.
In the Fourier expansion from Section~\ref{sec:local}, the terms
with $h\mid j$ contribute $a_h$ at every prime $p>m$.
For non-real powers $\xi^{gj}$ we pair $j$ with $-j$.
Since $\widehat P(-j)=\widehat P(j)$ is real, \eqref{eq:nonreal}
and absolute summability give a total contribution $O_g(1)$
after summing with weight $1/p$. The real nonprincipal powers
correspond precisely to $j\equiv h/2\pmod h$, with total weight
\[
 \sum_{j\equiv h/2\bmod h}|\widehat P(j)|
 \ll_g \sum_{k\in\Z}\frac{1}{h^2(k+1/2)^2}\ll_g h^{-2}.
\]
Consequently
\begin{align*}
 \sum_{m<p\le Y}\frac{1-P(\xi(p)^g)}p
 &=(1-a_h)(T-\log_2 m)+O_g\!\left(1+\frac{\log m}{h^2}\right)\\
 &\ge\delta_g(T-\log_2m)
   +\frac{\pi\sin(\pi/g)}{6g}\frac{T}{h^2}-O_g(1).
\end{align*}
Here the one-sided bound following \eqref{eq:ah} absorbs the
error from the real powers, since $\log m\le2\log T=o(T)$.

For $p\le m$ with $p\nmid m$ we use $(1-1/p)U_p(\xi(p))\le1$.
For $p>m$ the logarithm of this factor is
$-(1-P(\xi(p)^g))/p+O(1/p^2)$. The primes dividing $m$ supply
$\prod_{p\mid m}(1-1/p)=\varphi(m)/m$ when omitted from
Mertens' product. Thus, using $h\le m$, we obtain
\[
 \frac{\sqrt m}{\pi\varphi(m)}\mathcal E_\xi(Y)
 \ll_g (\log Y)^{1-\delta_g}
 \frac{(\log m)^{\delta_g}}{\sqrt m}
 \exp\!\left(-\frac{\pi\sin(\pi/g)}{6g}\frac{T}{m^2}\right).
\]
Putting $u=T/m^2$ gives $m^{-1/2}=T^{-1/4}u^{1/4}$, and the
exponential absorbs $u^{1/4}$. This proves \eqref{eq:productuncond}.

\begin{proof}[Proof of Theorem~\ref{thm:uncond}]
Take $Q=q/2$ and $y=y_1=q$ in Proposition~\ref{prop:arc}.
Both sums in \eqref{eq:a} and \eqref{eq:b} are empty.
Apply Lemma~\ref{lem:mv} and $\max\{1,|1-f(2)|\}\le2$ in
\eqref{eq:arc}, then use \eqref{eq:productuncond} with $Y=q$.
The error is absorbed since $4/5<1-\delta_3\le1-\delta_g$.
\end{proof}

Taking $Y=\log x$ instead and maximizing over the pairs in
\eqref{eq:finite} gives the unconditional estimate
\begin{equation}\label{eq:finiteupper}
 \mathcal P_g(x)\ll_g
 \frac{(\log_2 x)^{1-\delta_g}(\log_4 x)^{\delta_g}}{(\log_3 x)^{1/4}} .
\end{equation}

\clearpage
\begingroup
\setlength{\abovedisplayskip}{6pt}
\setlength{\belowdisplayskip}{6pt}
\setlength{\abovedisplayshortskip}{3pt}
\setlength{\belowdisplayshortskip}{4pt}
\section{The distribution at absolute thresholds}\label{sec:absolute}
\begin{proof}[Proof of Corollary~\ref{cor:absolute}]
Let $N$ and $V_j(Q)$ refer to the chosen dyadic family.
Since $V<V_J(Q)$, we have $A=N\Phi_g(Q,V)\ge J$.
The local bound $U_p(v)\le(1-1/p)^{-1}$ and Mertens' theorem
give $\mathcal P_g(x)\ll\log_2 x$. Thus \eqref{eq:finite} for the
full family gives $V\ll\log_2 Q$ in either family. By
\eqref{eq:familysize}, $j=\lfloor N/V\rfloor$ satisfies
$J\le j=o(N)$ as $V\to\infty$. Now \eqref{eq:moving} gives
$V_j(Q)\ll\log_2 V<V$ for large $Q$, so $A<j$.
Hence \eqref{eq:moving} applies to both $A$ and $A+1$.
Even in the presence of ties we have
\[
 V_{A+1}(Q)\le V<V_A(Q),\qquad
 \frac{\mathcal P_g(N/(A+1))}{\mathcal P_g(N/A)}\longrightarrow1,
\]
where the second assertion follows from \eqref{eq:scaling}.
We conclude that
\begin{equation}\label{eq:inverse}
 V=(1+o(1))\mathcal P_g\!\left(\frac1{\Phi_g(Q,V)}\right).
\end{equation}

\subsection*{Bounds on the double logarithmic scale}
Write $D=\log_2(N/A)=\log_2(1/\Phi_g(Q,V))$. Applying
\eqref{eq:Plower} and \eqref{eq:finiteupper} to \eqref{eq:inverse}
gives
\[
 (c_g-o(1))\frac{D^{1-\delta_g}(\log_3 D)^{\delta_g}}{(\log D)^{1/4}}
 \le V\ll_g
 \frac{D^{1-\delta_g}(\log_2 D)^{\delta_g}}{(\log D)^{1/4}}.
\]
It follows that $\log D\sim(\log V)/(1-\delta_g)$ and
$\log_j D\sim\log_j V$ for $j=2,3$. Hence unconditionally
\[
 \bigl(c_g(1-\delta_g)^{1/4}-o(1)\bigr)(\log_3 V)^{\delta_g}
 \le \frac{V(\log V)^{1/4}}{D^{1-\delta_g}}
 \ll_g(\log_2 V)^{\delta_g}.
\]
Under GRH we may use \eqref{eq:Pupper} in place of
\eqref{eq:finiteupper}, giving the sharper upper bound
\[
 \frac{V(\log V)^{1/4}}{D^{1-\delta_g}}
 \le\bigl(2^{\delta_g}c_g(1-\delta_g)^{1/4}+o(1)\bigr)
       (\log_3 V)^{\delta_g}.
\]
In particular, even without GRH we obtain
\[
 D=V^{1/(1-\delta_g)}(\log V)^{1/(4(1-\delta_g))+o(1)}.
\]
Since $\Phi_g(Q,V)=\exp(-\exp D)$, this proves the dyadic assertion.
The explicit range follows from \eqref{eq:lower} for the full
family and from \eqref{eq:countdown} and \eqref{eq:Plower} for
the squarefree family.

\subsection*{Conductors up to $Q$}
In the explicit range, decompose the conductors into
$X<q\le2X$ with $X=Q/2^r\ge\sqrt Q$ and $r\ge1$, leaving
a remainder with $q\le2\sqrt Q$. Uniformly over these intervals,
\[
 \frac{(\log_2 X)^{1-\delta_g}(\log_5 X)^{\delta_g}}{(\log_3 X)^{1/4}}
 =(1+o(1))
 \frac{(\log_2 Q)^{1-\delta_g}(\log_5 Q)^{\delta_g}}{(\log_3 Q)^{1/4}}.
\]
Thus $V$ lies in the explicit range with $\varepsilon/2$ in place
of $\varepsilon$ on every such interval. The preceding bounds for
the double logarithm apply uniformly.

By \eqref{eq:familysize} and dyadic summation, the remainder
contains $O_g(\sqrt Q(\log Q)^{\tau(g)-2})$ characters. The interval
$Q/2<q\le Q$ alone contributes at least $J(Q/2)=Q^{1-o(1)}$
characters above $V$, where $J(Q/2)$ denotes $J$ evaluated at $Q/2$.
The proportion on the retained intervals is a weighted average of
their proportions. Thus $\log_2(1/\Phi_g)$ lies between the two
extreme dyadic values before we restore the remainder. Restoring it
multiplies the proportion by $1+o(1)$ and changes $\log_2(1/\Phi_g)$
by $o(1)$, giving the same bounds for $q\le Q$.
\end{proof}
\par\endgroup

\clearpage
\phantomsection

\end{document}